\documentclass[12pt]{amsart}
\usepackage{latexsym,amsmath, amscd, amssymb, amsthm, euscript, mathrsfs, stmaryrd}
\usepackage[all]{xy}
\usepackage{hyperref}
\usepackage[colorinlistoftodos]{todonotes}
\usepackage[cal=boondoxo, scr=boondoxo]{mathalfa}
\usepackage{graphicx}
\graphicspath{ {./images/} }

\newtheorem{thm}[subsection]{Theorem}

\newtheorem{thm/def}[subsection]{Theorem/Definition}

\newtheorem{cor}[subsection]{Corollary}

\newtheorem{lem}[subsection]{Lemma}

\newtheorem{prop}[subsection]{Proposition}

\theoremstyle{definition}

\newtheorem{defn}[subsection]{Definition}

\theoremstyle{definition}

\theoremstyle{definition}

\newtheorem{rem}[subsection]{Remark}

\newtheorem{example}[subsection]{Example}
\numberwithin{equation}{subsection}

\newtheorem{pg}[subsection]{}

\newcommand{\R}{\mathrm{R}}

\newcommand{\V}{\mathbb{V}}

\newcommand{\mc}{\mathcal }

\newcommand{\Sp}{\text{\rm Spec}}

\newcommand{\Alg}{\text{\rm Alg}}

\newcommand{\dR}{\text{dR}}

\newcommand{\mls}{\mathscr}

\newcommand{\Et}{\text{\rm \'{E}t}}

\newcommand{\red}{\text{\rm red}}

\newcommand{\cHom}{\mathscr{H}\!{\it om}}

\DeclareMathOperator{\Pic}{Pic}

\DeclareMathOperator{\romanHom}{Hom}
\DeclareMathOperator{\End}{End}
\DeclareMathOperator{\DM}{DM}

\newcommand{\mmu}{{\mu \!\!\!\!\mu }}
\newcommand{\aalpha}{{\alpha\!\!\!\!\alpha }}

\newcommand{\et}{\text{\rm \'et}}

\newcommand{\fppf}{\mathrm{fppf}}

\newcommand{\op}{\mathrm{op}}

\newcommand{\Ab}{\mathrm{Ab}}

\newcommand{\grp}{\mathscr{G}\mathrm{rp}}
\newcommand{\fgrp}{\mathrm{f}\mathscr{G}\mathrm{rp}}

\newcommand{\Art}{\mathrm{Art}}

\newcommand{\image}{\mathrm{im}}

\newcommand{\CW}{\mathrm{CW}}
\newcommand{\BW}{\mathrm{BW}}

\newcommand{\TC}{\mathrm{TC}}
\newcommand{\uTC}{\underline {\mathrm{TC}}}
\newcommand{\ufTC}{\underline {\mathrm{TC}}^{\text{\rm for}}}
\newcommand{\W}{\mathrm{W}}
\newcommand{\D}{\mathrm{D}}
\newcommand{\uDM}{\underline {\mathrm{DM}}}

\newcommand{\bB}{\mathbf{B}}
\newcommand{\fl}{\text{\rm fl}}
\newcommand{\rH}{\text{\rm H}}
\newcommand{\bG }{\mathbf{G}}
\newcommand{\F}{\mathrm{F}}
\newcommand{\C}{\mathbf{C}}
\newcommand{\fC}{\mathbf{C}^{\text{\rm for}}}

\usepackage{tikz-cd}

\usepackage{rotating}

\AtBeginDocument{%
   \def\MR#1{}
}

\begin{document}

\title[Flat cohomology]{The structure of  flat cohomology}

\author{Danny Bragg and Martin Olsson}

\begin{abstract}
We analyze the structure of the flat cohomology of a smooth proper morphism with coefficients in a finite flat commutative group scheme. We discuss certain companion group schemes associated to height $1$ group schemes, which capture the unipotent and multiplicative parts of cohomology, and the Dieudonn\'e theory of flat cohomology groups. We also discuss Artin--Mazur formal groups.
\end{abstract}

\maketitle

\setcounter{tocdepth}{1}
\tableofcontents

\section{Statement of results}

In previous work \cite{BraggOlssonI} we proved various general representability results for flat cohomology.  These results imply, in particular, that if $f\colon X\rightarrow \Sp (k)$ is a smooth proper scheme over a field $k$ and if $\bG$ is a finite flat abelian group scheme over $X$ then the flat cohomology groups $\R ^nf_*\bG$ are affine group schemes of finite type over $k$. The purpose of this article is to study the structure of these group schemes in more detail.

\begin{rem}\label{R:1.1} The B\'egueri resolution \cite[2.2.1]{Begueri} provides a canonical resolution $G\rightarrow \bB ^0\rightarrow \bB ^1$ of an abelian finite locally free group scheme $G$ by smooth group schemes.  Many of our results are about complexes of smooth group schemes, viewed as objects of the derived category of fppf sheaves,  which therefore includes abelian finite locally free group schemes but is a slightly more general setting.
\end{rem}

\subsection*{Companion group schemes}
\begin{pg}
Key to our understanding of flat cohomology groups are certain group schemes $\varpi ^G$ and $\nu ^G$ associated to a finite flat abelian group scheme $G$, which fit into a short exact sequence on the Frobenius twist $X^{(p)}$ of $X$
$$
0\rightarrow G^{(p)}\rightarrow \varpi ^G\rightarrow \nu ^G\rightarrow 0.
$$

To illustrate the interest in these group schemes we explain our main result in the case when $f\colon X\rightarrow \Sp (k)$ is a smooth proper scheme over a perfect field $k$ (see \ref{T:5.2} for a more general statement).

Let $G$ be a finite flat group scheme of height $\leq 1$ over $X$.  By \cite[expos\'e $\text{VII}_{A}$, Remarque 7.5]{SGA31} such a group scheme has an attached pair $(\mc V, \rho )$, where $\mc V$ is a vector bundle on $X$ and $\rho :\F _X^*\mc V\rightarrow \mc V$ is a Frobenius-semilinear endomorphism of $\mc V$. Given this pair we can consider the cohomology $\rH ^n(X, \mc V)$ with the semilinear endomorphism $\rH ^n(\rho )$ induced by $\rho $.  By loc. cit. this pair $(\rH ^n(X, \mc V), \rH ^n(\rho ))$ corresponds to a finite flat group scheme of height $\leq 1$, denoted $G_{(\rH ^n(X, \mc V), \rH ^n(\rho ))}$.
\end{pg}

\begin{thm}\label{T:theoremA}
(i) There is a long exact sequence of group schemes
$$
\cdots \rightarrow G_{(\rH ^{n+1}(X, \mc V), \rH ^{n+1}(\rho ))}\rightarrow \R ^{n+1}f_*G\rightarrow \R ^{n}f^{(p)}_*\nu ^G\rightarrow G_{(\rH ^{n+2}(X, \mc V), \rH ^{n+2}(\rho ))}\rightarrow \cdots .
$$

(ii) $\R ^{n}f^{(p)}_*\varpi ^G\simeq G_{(\rH ^n(X, \F _X^*\mc V), \rH ^n(\F _X^*\rho ))}.$  In particular, $\R ^{n}f^{(p)}_*\varpi ^G$ is representable by a finite locally free connected group scheme of height $\leq 1$.

(iii) The restriction of $\R ^nf_*G$ to the perfect site of $\Sp (k)$ (see \cite[\S 2]{Milne76}) is isomorphic to the restriction of $\R ^{n-1}f^{(p)}_*\nu ^G$.
\end{thm}

The proof of \ref{T:theoremA} is given in section \ref{S:section3} (see in particular \ref{T:5.2} for a more general statement).

\subsection*{Dieudonn\'e theory}

\begin{pg}\label{P:1.2}
    Let $k$ be a field and let $\Art _k$ denote the category of Artinian $k$-algebras.  Let $X/k$ be a smooth proper geometrically connected scheme and let $\bG$ be a bounded complex of smooth affine group schemes over $X$.  For $A\in \Art _k$ let $X_A$ denote the base change $X\times _{\Sp (k)}\Sp (A)$. 
Artin and Mazur \cite{MR457458} studied the functors $\Phi^i(X,\mathbf{G})$ on $\Art_k$ defined by sheafifying with respect to the \'etale topology the functors
\[
    A\mapsto \ker(\rH ^i(X_A,\mathbf{G})\to \rH ^i(X_{A_{\red}},\mathbf{G})),
\]
where $A_{\red}$ is the quotient of $A$ by its nilradical.
We will also consider the fppf-sheafifications of these functors, which we denote by $\Phi ^i_{\fl}(X, \bG )$.
\end{pg}
\begin{example}
 Of particular interest is the case when $\mathbf{G}=\mathbf{G}_m$. In degree 1, the resulting functor $\Phi^1(X,\mathbf{G}_m)$ is the completion of the Picard scheme of $X$ at the identity, and in degree 2 it is the formal Brauer group. Artin and Mazur gave conditions under which $\Phi^i(X,\mathbf{G}_m)$ is prorepresentable. If this is the case, then $\Phi^i(X,\mathbf{G}_m)$ is referred to as the \textit{Artin--Mazur formal group} of $X$ (in degree $i$).
\end{example}

 \begin{rem} 
 The functors $\Phi ^i(X, \mathbf{G})$ and $\Phi ^i_\fl (X, \mathbf{G})$ depend only on the image of $\mathbf{G}$ in the derived category of fppf-sheaves on $X$.  Using the B\'egueri resolution these functors therefore also make sense for $\mathbf{G}$ a finite abelian locally free group scheme on $X$ (see \ref{R:1.1}).
 \end{rem}
 \begin{rem} 
 The functors $\Phi ^i(X, \mathbf{G})$ and $\Phi ^i_\fl (X, \mathbf{G})$ depend only on the restriction of $\mathbf{G}$ to the category of Artinian $k$-algebras over $X$
 \end{rem}

 \begin{rem}
     As noted in \ref{P:4.5}, for a finite abelian locally free group scheme $\mathbf{G}$ on $X$ the functor $\Phi ^i_\fl (X, \mathbf{G})$ is the completion at the identity $\widehat {\R ^if_*\mathbf{G}}$ of the functor $\R ^if_*\mathbf{G}$.
 \end{rem}

The functors $\Phi ^i(X, \mathbf{G})$ are not always pro-representable and in \ref{P:10.12} we give a precise criterion for that to be the case.  The functors $\Phi ^i_\fl (X, \mathbf{G})$, on the other hand, enjoy better properties.

\begin{thm}[{\cite[Proposition 2.7.5]{MR563468}}]\label{thm:flat Artin Mazur formal group is prorep}
    Let $X$ be a smooth proper scheme over a field $k$, and let $\mathbf{G}$ be a bounded complex of smooth affine group schemes on $X$. For each $i$, the functor $\Phi^{i}_{\fl}(X,\mathbf{G})$ is prorepresentable.
\end{thm}

We present a different argument than Raynaud's proof in section \ref{S:section9}.

\begin{pg} Assume now that $k$ is perfect of positive characteristic $p$.
Let $\mathscr{D}_k=\W(k)_{\sigma}[\F,V]$ denote the \textit{Dieudonn\'{e} ring} of $k$, which is the noncommutative polynomial ring over $\W(k)$ in the variables $\F,V$ subject to the relations
    \[
        \F V=V \F=p,\hspace{1cm}\F x=\sigma(x)\F \hspace{1cm}V\sigma(x)=xV
    \]
    for $x\in W(k)$. Given a formal group  $G$ over $k$ (or more generally a presheaf of abelian groups on the category of Artinian $k$-algebras), the \textit{contravariant Dieudonn\'{e} module} of $G$ is defined by
    \[
        \mathrm{M}(G)=\romanHom(G,\widehat{\CW})
    \]
    where the right  side denotes the group of homomorphisms of presheaves of groups, and $\widehat {\CW}$ is the formal completion of the group of Witt covectors $\CW$ \cite[II.1.5]{Fontaine} (this definition is reviewed in \ref{P:5.1}). The group $\mathrm{M}(G)$ has a structure of left module over the ring $\End(\widehat{\CW})$ arising from the structure of $\widehat {\CW}$ (see section \ref{S:section5} for more discussion).
    If $G$ is a group scheme over $k$, we write $\mathrm{M}(G)$ for the contravariant Dieudonn\'{e} module of the formal completion of $G$.
 
We will also consider the covariant Dieudonn\'e module of $G$, denoted $\DM (G)$ -- see \ref{P:5.6}.
    
 \end{pg}   
 
 \begin{thm}[Part of \ref{thm: DM and CT for Phi^i}]
     Let $\mathbf{G}$ be a bounded complex  of smooth connected formal groups over $X$. 
    For each $i$, there is a  canonical isomorphism
$$
        \DM(\Phi^i_{\fl}(X,\mathbf{G}))\simeq \rH ^i(X,\DM_X(\mathbf{G}))
$$
    of Dieudonn\'{e} modules, where $\uDM _X(\mathbf{G})$ is a relative version of the contravariant Dieudonn\'e module (see \ref{P:5.27}).
\end{thm}

\begin{pg}\label{P:1.9intro}
After studying results for general complexes of smooth group schemes, which yield results for finite locally free group schemes, we then turn to the structure of the cohomology of $\mmu _p$. We prove several results about the structure of $\DM (\Phi ^i_\fl (X, \mmu _p))$.  For the purposes of this introduction we explain the most basic result (see \ref{thm:dieudonne module computation, de rham version} for other statements).

Let $\varpi _X$ and $\nu _X$ be the companion group schemes of $\mmu _{p, X}$. 
There is a natural exact sequence
$$
0\rightarrow \mmu _{p, X^{(p)}}\rightarrow \varpi _X\rightarrow \nu _X\rightarrow 0
$$
which yields, by taking derived pushforwards and using 
 the fact that $X^{(p)}\simeq X$ since $k$ is perfect (so we drop the Frobenius twists from the notation), a long exact sequence of group schemes over $k$
$$
\cdots \rightarrow \R ^{i-1}f_*(X, \nu _X)\rightarrow \R ^if_*(X, \mmu _p)\rightarrow \R ^if_*(X, \varpi _X)\rightarrow \cdots .
$$
Looking at the associated formal groups and taking Dieudonn\'e modules we get a long exact sequence 
\begin{equation}\label{E:sequence}
\cdots \rightarrow \DM (\widehat {\R^{i-1}f_*(X, \nu  _X)})\rightarrow \DM (\Phi ^i(X, \mmu _p))\rightarrow \DM (\widehat {\R ^{i}f_*(X, \varpi _X)})\rightarrow \cdots .
\end{equation}
There is a description of this sequence in terms of de Rham cohomology.  Following \cite[I, 2.2.2]{Ill79} define $B_n\Omega ^1_X$ inductively by the formulas
$$
B_0\Omega ^1_X:= 0, \ \ B_1\Omega ^1_X:= B\Omega ^1_X (\text{image of the differential}), \ \ \xymatrix{C^{-1}\colon B_n\Omega ^1_{X^{(p)}}\ar[r]^-{\simeq }& B_{n+1}\Omega ^1_{X}/B_1\Omega ^1_X,}
$$
where $C^{-1}$ is the inverse Cartier operator. By \cite[I, 2.2.3]{Ill79} we have $B_n\Omega ^1_X\subset B_{n+1}\Omega ^1_X$ and (see \cite[I, 2.5.5]{Ill79}) we set
$$
B_\infty \Omega ^1_X:= \cup _{n\geq 1}B_n\Omega ^1_{X}\subset \Omega ^1_X.
$$
The Cartier operator induces a map $C\colon B_\infty \Omega ^1_X\rightarrow B_\infty \Omega ^1_X$.
\end{pg}

\begin{thm}[Special case of {\ref{thm:dieudonne module computation, de rham version}}] (i) The Dieudonn\'e module $\DM (\R^if_*\nu _X)$ is isomorphic to $\rH ^i(X, B_\infty \Omega ^1_X)$ with $\F$ acting by $0$ and $V$ acting by $C$.

(ii) The Dieudonn\'e module $\DM (\widehat {\R^if_*\varpi _X})$ is isomorphic to $\rH ^i(X, \mls O_X)$ with $\F$ acting by the Frobenius morphism and $V$ acting by $0$.

(iii) We have $\DM (\Phi ^i_\fl (X, \mmu _p))\simeq \rH ^i(X, \xymatrix{\mls O_X\ar[r]^-d& B_\infty \Omega ^1_X})$.

(iv) Via these isomorphisms the sequence \eqref{E:sequence} is identified with the long exact sequence of cohomology associated to the natural distinguished triangle
$$
B_\infty \Omega ^1_X[-1]\rightarrow (\xymatrix{\mls O_X\ar[r]^-d& B_\infty \Omega ^1_X})\rightarrow \mls O_X.
$$
\end{thm}

\begin{rem}\label{R:1.14}
There is a natural map $[\mathscr{O}_X\xrightarrow{d}B_{\infty}\Omega^1_X]\to\Omega^{\bullet}_X$ given by the inclusion in degrees 0 and 1. There is an induced map (see \ref{thm:dieudonne module computation, de rham version})
\begin{equation}\label{eq:DM to de Rham cohomology}
    \DM(\widehat{\R ^if_*\mmu_p})\to \rH ^i_{\dR}(X/k)
\end{equation}
In degree $i=1$, this gives a map
\[
    \DM(\widehat{\Pic_X[p]})\to \rH ^1_{\dR}(X/k)
\]
As explained by Illusie \cite[II.6.14, pg. 648]{Ill79}, this map is an injection, and agrees with Oda's inclusion \cite[Corollary 5.12]{MR241435}. The map~\eqref{eq:DM to de Rham cohomology} is not injective in general for $i\geq 2$. For instance, if $\R ^if_*\mmu_p$ is positive dimensional (which can happen; see \cite[Example 11.3]{BraggOlssonI}), then the Dieudonn\'{e} module of its completion will be an infinite dimensional vector space over $k$.
\end{rem}

\subsection{Acknowledgements}
The authors gratefully acknowledge the support of the National Science Foundation under NSF Postdoctoral Research Fellowship DMS-1902875 and NSF grant DMS-1840190 (Bragg), and NSF grant DMS-1902251 (Olsson),  NSF FRG grant DMS-2151946 (Olsson), and Olsson was also partially supported by the Simons Collaboration on Perfection in Algebra, Geometry, and Topology.

\subsection{AI disclosure} The original version of this article was written without the use of AI.  Anthropic's Claude Opus 5 was used for editing subsequent drafts.

\section{Companion group schemes}

\begin{pg}\label{P:basicsetup} Let $f\colon X\rightarrow S$ be a smooth morphism of algebraic spaces over $\mathbf{F}_p$ and form the standard diagram
\begin{equation}\label{E:thestandarddiagram}
\xymatrix{
X\ar@/^2pc/[rr]^-{\F_X}\ar[r]^-{\F_{X/S}}\ar[rd]_-f& X^{(p)}\ar[d]^-{f^{(p)}}\ar[r]^-\psi & X\ar[d]^-f\\
& S \ar[r]^-{\F _S}& S,}
\end{equation}
where $\F _X$ and $\F _S$ are the absolute Frobenius morphisms, $\F _{X/S}$ is the relative Frobenius, and the square is cartesian.

Let $G/X$ be an abelian group scheme over $X$ with Frobenius twists $G^{(p)}:= \psi ^{-1}G$ over $X^{(p)}$ and $G':= \F_X^{-1}G$ over $X$.  Let $\varpi ^G$ denote $\F_{X/S*}G'$, let $\eta \colon G^{(p)}\rightarrow \F _{X/S*}G'$ be the adjunction map, and let $\nu ^G$ denote the cokernel of $\eta $.  Note that the assumption that $X/S$ is smooth implies that $\F$ is faithfully flat and locally of finite presentation so $\eta $ is injective and we have a short exact sequence
\begin{equation}\label{E:basicsequence}
0\rightarrow G^{(p)}\rightarrow \varpi ^G\rightarrow \nu ^G\rightarrow 0.
\end{equation}
Since $\F _{X/S}$ is finite and locally free, the sheaf $\varpi ^G$, and therefore also $\nu ^G$, is representable.
\end{pg}

\subsection{Structure of $\nu ^G$}
The projection $\text{pr}_2\colon X\times _{X^{(p)}}X\rightarrow X$ has a section $s$ given by the diagonal map.  Since $\F _{X/S}$ is finite locally free of rank $p^d$, where $d$ is the relative dimension of $X/S$ this section $s$ realizes $X\times _{X^{(p)}}X$ as a nilpotent thickening of $X$, and if  $\mls J\subset \mls O_{X\times _{X^{(p)}}X}$ denotes the ideal sheaf of $s$ then $\mls J^i/\mls J^{i+1}$ is locally free of finite rank on $X$ and $0$ for $i$ sufficiently large.  For $i\geq 1$ let $X\subset Y_i\subset X\times _{X^{(p)}}X$ denote the closed subscheme defined by $\mls J^i$, and let $\pi _i\colon Y_i\rightarrow X$ denote the projection. 

\begin{prop}\label{P:4.2}
Let $G/X$ be a flat affine commutative group scheme whose Frobenius kernel $G[\F ]$ is finite locally free over $X$ (this holds, for example, if $G$ is smooth, if $G$ has height $\leq 1$, or if $G = B[\F ^h]$ for a smooth commutative group scheme $B/X$ and $h\geq 1$).  Write $\omega _G$ for $e^*\Omega ^1_{G/X}$ and $\text{\rm Lie}(G)$ for $\omega _G^\vee $. Let $\mc K_i$ denote the kernel of the map $\pi _{i*}\pi _i^{-1}\F_{X/S}^{-1}G^{(p)}\rightarrow \F_{X/S}^{-1}G^{(p)}$ given by pullback along $s$, and let $N$ be an integer with $\mls J^N = 0$, so that $\mc K_N = \mc K_{N+1} = \cdots $; write $\mc K := \mc K_N$.

(i) Pullback along $s$ defines a morphism $\F_{X/S}^{-1}\varpi ^G\rightarrow \F_{X/S}^{-1}G^{(p)}$ splitting the sequence   \eqref{E:basicsequence} over the cover $\F _{X/S}\colon  X\rightarrow X^{(p)}$.  In particular $\F_{X/S}^{-1}\nu ^G\simeq \mc K$.

(ii) The map of group schemes $\pi _{i*}\pi _i^{-1}\F_{X/S}^{-1}G^{(p)}\rightarrow \pi _{i-1*}\pi _{i-1}^{-1}\F_{X/S}^{-1}G^{(p)}$ is surjective for all $i$, or equivalently the reduction maps $\mc K_i\rightarrow \mc K_{i-1}$ are surjective.  Consequently the maps $\mc K\rightarrow \mc K_i$ are surjective for all $i$.

(iii) The group scheme $\F_{X/S}^{-1}\nu  ^G$ has a finite decreasing filtration
$$
0 = U^N\subset \cdots \subset U^2\subset U^1 = \F_{X/S}^{-1}\nu ^G, \qquad U^i := \text{Ker}(\mc K\rightarrow \mc K_i),
$$
with canonical isomorphisms
$$
U^i/U^{i+1}\simeq \text{\rm Lie}(G')\otimes \mls J^i/\mls J^{i+1} = \F _X^*\text{\rm Lie}(G)\otimes \mls J^i/\mls J^{i+1}.
$$

(iv) The splitting in (i), the filtration in (iii), and the identification of the graded pieces in (iii) with the Lie algebra are functorial in $G$.
\end{prop}
\begin{proof}
Statement (i) is immediate, and gives $\F_{X/S}^{-1}\varpi ^G\simeq \mc K_N\times \F_{X/S}^{-1}G^{(p)}$ compatibly with the reduction maps for varying $i$, whence the identification of $\F_{X/S}^{-1}\nu ^G$ with $\mc K$.

To prove (ii) it is useful to formulate a separate lemma that will also be used in the proof of \ref{C:3} below.
\begin{lem}\label{L:absorb}
Let $N/X$ be a group scheme, $T$ an $X$-scheme, and $I\subset \mls O_T$ a quasi-coherent ideal such that $x^p = 0$ for every local section $x$ of $I$.  Then any $g\in N(T)$ restricting to the identity section on $V(I)$ satisfies $\F _{N/X}\circ g = e$; that is, $g$ factors through $N[\F ]$.
\end{lem}
\begin{proof}
 Indeed the absolute Frobenius of $T$ factors as $\F _T = \iota \circ \rho $ with $\rho \colon T\rightarrow V(I)$ and $\iota \colon V(I)\hookrightarrow T$, and under the identification $\F _{N/X} = (\F _{N}, a_{N})$ we get $\F _{N/X}\circ g = (g\circ \F _T, a_T) = (e\circ a_T, a_T) = e$.  
 \end{proof}
 
 Since every element of $\mls J$ has $p$-th power $0$ (the ideal $\mls J$ is generated by the sections $a\otimes 1-1\otimes a$, and $(a\otimes 1-1\otimes a)^p = a^p\otimes 1-1\otimes a^p = 0$), this applies to $T = Y_i\times _{X, \pi _i}U$ and shows that
$$
\mc K_i(U) = \text{Ker}\left (G'[\F ](Y_i\times _{X, \pi _i}U)\rightarrow G'[\F ](U)\right ).
$$
Now $G'[\F ] = (G[\F ])'$ is finite locally free of height $\leq 1$, so working Zariski locally on $X$ we may assume by \cite[VII${}_A$, 7.4, Th\'eor\`eme]{SGA31} that $\mls O_{G'[\F ]}\simeq \mls O_X[y_1, \dots, y_r]/(y_1^p, \dots , y_r^p)$ with the identity section given by $y_1 = \cdots = y_r = 0$.  Writing $I_i := \text{Ker}(\mls O_{Y_i\times _XU}\rightarrow \mls O_U)$ we therefore have $\mc K_i(U)\simeq I_i^{\oplus r}$, the conditions $y_j^p = 0$ being automatic, and (ii) follows from the surjectivity of $I_i\rightarrow I_{i-1}$.

For (iii), the closed immersion $Y_i\subset Y_{i+1}$ is defined by the square-zero ideal $\mls J^i/\mls J^{i+1}$, and similarly after base change to $U$.  For a square-zero closed immersion $T_0\subset T$ of $X$-schemes with ideal $\mls I$, sending $g$ to $g^\sharp -e_T^\sharp $ identifies $\text{Ker}(G'(T)\rightarrow G'(T_0))$ with $\text{Der}_{\mls O_X}(\mls O_{G'}, \mls I) = \text{Hom}_{\mls O_{T_0}}(a_{T_0}^*\omega _{G'}, \mls I)$, where $\omega _{G'} = e^*\Omega ^1_{G'/X}$; this bijection is additive because for $a$ in the augmentation ideal we may write $\Delta (a) = a\otimes 1+1\otimes a+\sum _kb_k\otimes c_k$ with $b_k, c_k$ in the augmentation ideal, and the resulting cross terms lie in $\mls I^2 = 0$.  Applying this to $Y_i\times _XU\subset Y_{i+1}\times _XU$, and noting that $\mls J^i/\mls J^{i+1}$ is an $\mls O_X$-module, we obtain canonical isomorphisms
$$
\text{Ker}(\mc K_{i+1}\rightarrow \mc K_i)\simeq \cHom _{\mls O_X}(\omega _{G'}, \mls J^i/\mls J^{i+1}).
$$
By (ii) the map $\mc K\rightarrow \mc K_{i+1}$ is surjective, so $U^i/U^{i+1}\simeq \text{Ker}(\mc K_{i+1}\rightarrow \mc K_i)$.  Finally $\omega _{G'} = \F _X^*\omega _G$, and $\omega _G\simeq \omega _{G[\F ]}$ is locally free with dual $\text{\rm Lie}(G)$, which gives the stated form of the graded pieces.

Finally the functoriality in (iv) follows from the construction.
\end{proof}

\begin{cor}\label{C:1} Let $G/X$ be a flat affine commutative group scheme whose Frobenius kernel $G[\F ]$ is finite locally free over $X$. The group scheme $\nu ^G$ is fppf locally on $X^{(p)}$ an extension of vector groups.  In particular, $\nu ^G$ is a smooth affine group scheme over $X^{(p)}$.
\end{cor}
\begin{proof}
Indeed it suffices to verify the indicated property for $\F_{X/S}^{-1}\nu ^G$, which follows from \ref{P:4.2} (iii).
\end{proof}

\begin{rem}
The hypothesis on $G[\F ]$ in \ref{P:4.2} cannot be dropped, even for $G$ finite locally free of finite height over a smooth base.  Take $X = \mathbf{A}^1_k = \Sp (k[t])$ and let $G_0 = \{(x,y)\in \mathbf{G}_a^2\ :\ x^p = 0, \ y^p = tx\}$, a closed subgroup scheme of $\mathbf{G}_a^2$ which is finite locally free of rank $p^2$ (its coordinate ring is free of rank $p$ over $\mls O_X[x]/(x^p)$) and of height $2$, since $\F (x,y) = (0, tx)$ and $\F ^2 = 0$.  Here $\mls O_{G_0[\F ]} = k[t][x,y]/(x^p, y^p, tx)$ has fibers of rank $p$ over $t\neq 0$ and of rank $p^2$ over $t = 0$, so $G_0[\F ]$ is not flat and $\omega _{G_0} = \mls O_X/(t)\oplus \mls O_X$ is not locally free.  Since $\mls O_{G_0'} = k[t][x,y]/(x^p, y^p-t^px)$ and every local section of $\mls J$ has $p$-th power $0$, \ref{P:4.2} (i) identifies the sections of $\F _{X/S}^{-1}\nu ^{G_0}$ over $U = \Sp (A)$ with the pairs $(b,c)\in I^{\oplus 2}$ satisfying $t^pb = 0$, where $I = \text{Ker}(\mls O_{Y\times _XU}\rightarrow A)$.  The functor $A\mapsto A[t^p]$ is represented by $\Sp (k[t][z]/(t^pz))$, which is not flat over $k[t]$, so $\F _{X/S}^{-1}\nu ^{G_0}$ is not flat over $X$ and therefore $\nu ^{G_0}$ is not smooth over $X^{(p)}$.  In particular \ref{C:1} fails for $G_0$.  Replacing $\mathbf{A}^1$ by $\mathbf{P}^1$, $x$ by a section of $\mls O(-1)$ and $t$ by a nonzero section of $\mls O(1)$ gives such an example over a smooth proper base.
\end{rem}

\begin{cor}\label{C:2} The functor $G\mapsto \nu ^G$ is exact on the category of finite locally free group schemes over $X$ of height $\leq 1$.
\end{cor}
\begin{proof}
This follows from the fact that the Lie algebra functor on this category is exact and \ref{P:4.2} (iii).
\end{proof}

\begin{pg}\label{P:2.8}
    There is a map
$$
\alpha \colon  \F _{X/S*}G\rightarrow G^{ (p)}
$$
defined as follows.  For a morphism $U\rightarrow X^{(p)}$ we get a commutative diagram
$$
\xymatrix{
U\ar[d]\ar@/^2pc/[rr]^-{\F _U}\ar[r]_-{\xi}& X\times _{\F _{X/S}, X^{(p)}}U\ar[r]\ar[d]& U\ar[d]\\
X^{(p)}\ar[r]^-\psi \ar@/_2pc/[rr]_-{\F _{X^{(p)}}}& X\ar[r]^-{\F _{X/S}}& X^{(p)},}
$$
where $\xi $ is the unique morphism defined by the fact that the right square is cartesian.  Pullback along $\xi $ therefore defines a morphism
$$
\F _{X/S*}G (U) = G(X\times _{\F _{X/S}, X^{(p)}}U)\rightarrow G^{(p)}(U),
$$
which as $U$ varies defines the morphism $\alpha $. 
\end{pg}

\begin{cor}\label{C:3} Let $G$ be a flat finite type affine group scheme over $X$ with Frobenius kernel $G[\F]\subset G$.   Then the induced map $\nu ^{G[\F]}\rightarrow \nu ^G$ is an isomorphism.
\end{cor}
\begin{proof}
Since every local section of $\mls J$ has $p$-th power $0$, \ref{L:absorb} applied to $T = Y\times _{X, \pi }U$ gives, for every $U\rightarrow X$,
$$
\text{Ker}\left (G'(Y\times _{X, \pi }U)\rightarrow G'(U)\right ) = \text{Ker}\left (G'[\F ](Y\times _{X, \pi }U)\rightarrow G'[\F ](U)\right ),
$$
and $G'[\F ] = (G[\F ])'$.  By \ref{P:4.2} (i) these two groups are the sections over $U$ of $\F _{X/S}^{-1}\nu ^G$ and of $\F _{X/S}^{-1}\nu ^{G[\F ]}$ respectively, compatibly with the map induced by $G[\F ]\subset G$, so that map becomes an isomorphism after applying $\F _{X/S}^{-1}$.  Since $\F _{X/S}$ is faithfully flat, $\F _{X/S}^{-1}$ reflects isomorphisms.
\end{proof}

\begin{cor}\label{C:4} Let $G$ be a flat finite type affine group scheme over $X$. Then  the Frobenius morphism $\F \colon  \nu ^G\rightarrow \nu ^{G'}$ is $0$.
\end{cor}
\begin{proof} After applying $\F _{X/S}^{-1}$ this map sends a section $g$ of $\F _{X/S}^{-1}\nu ^G$, viewed via \ref{P:4.2} (i) as a section of $G'$ over $Y\times _{X, \pi }U$ restricting to the identity on $U$, to $\F _{G'/X}\circ g$, which is $e$ by \ref{L:absorb}.
\end{proof}

\begin{pg} Let $G/X$ be a finite abelian locally free group scheme of height $\leq 1$ and consider its Begueri resolution \cite[2.2.1]{Begueri}
\begin{equation}\label{E:Begueri}
0\rightarrow G\rightarrow \bB ^0\rightarrow \bB ^1\rightarrow 0.
\end{equation}
Since $\bB ^0$ and $\bB ^1$ are smooth and connected their Frobenius morphisms are surjective, so we get a commutative diagram
\begin{equation}\label{E:Frobdiagram}
\xymatrix{
0\ar[r]& G\ar[d]^-0\ar[r]& \bB ^0\ar@{->>}[d]^-{\F}\ar[r]& \bB ^1\ar@{->>}[d]^-{\F }\ar[r]& 0\\
0\ar[r]& G'\ar[r]& \bB ^{0\prime }\ar[r]& \bB ^{1\prime }\ar[r]& 0,}
\end{equation}
where the left vertical map is $0$ since $G$ has height $\leq 1$.  By the snake lemma we get an exact sequence of groups schemes of height $\leq 1$
\begin{equation}\label{E:2.11.3}
0\rightarrow G\rightarrow \bB ^0[\F]\rightarrow \bB ^1[\F ]\rightarrow G'\rightarrow 0.
\end{equation}
\end{pg}

\begin{cor}\label{C:5}
The sequence induced by \eqref{E:Frobdiagram}
$$
0\rightarrow \nu ^G\rightarrow \nu ^{\bB ^0}\rightarrow \nu ^{\bB ^1}\rightarrow \nu ^{G'}\rightarrow 0
$$
is exact.
\end{cor}
\begin{proof}
This follows from \ref{C:3} and the exactness of the functor $G\mapsto \nu ^G$ on group schemes of height $\leq 1$ applied to \eqref{E:2.11.3}, combined with the observation that $\text{Ker}(\bB ^1[F]\rightarrow G')\simeq \text{Coker}(G\rightarrow \bB ^0[F])$ is also of height $\leq 1$.
\end{proof}

\subsection*{Calculation of $\R ^1\F_{X/S*}G'$}

\begin{lem}\label{L:smoothvanishing} (i) Let $\bB $ be a smooth group scheme over $X$.  Then $\R ^i\F _{X/S*}\bB = 0$ for $i>0$.

(ii) If $G$ is a finite locally free group scheme over $X$ then $\R ^i\F _{X/S*}G = 0$ for $i>1$.
\end{lem}
\begin{proof} 
Fix $i>0$.
The sheaf $\R ^i\F _{X/S*}\bB $ is the sheafification of the presheaf sending $U\rightarrow X^{(p)}$ to the cohomology $\rH ^i((X\times _{X^{(p)}}U)_{\text{fppf}}, \bB )$.  Now since $\bB$ is smooth we can by \cite[Th\'{e}or\`{e}me 11.7]{MR0244271} also describe this cohomology group as $\rH ^i((X\times _{X^{(p)}}U)_{\et }, \bB )$.  Since the morphism $X\times _{X^{(p)}}U\rightarrow U$ is purely inseparable it induces an equivalence on \'etale sites.  It follows that any class in $\rH ^i((X\times _{X^{(p)}}U)_{\et }, \bB )$ vanishes after base change along an \'etale cover $U'\rightarrow U$.  From this statement (i)  follows.  Statement (ii) follows from (i) and consideration of the cohomology of the Begueri resolution of $G$.
\end{proof}

\begin{pg}
Let $G/X$ be a finite locally free abelian group scheme of height $\leq 1$ with Begueri resolution \eqref{E:Begueri}.  Applying $\R \F _{X/S*}$ to the Frobenius twist of \eqref{E:Begueri} and using \ref{L:smoothvanishing} we obtain an exact sequence
$$
0\rightarrow \F_{X/S*}G'\rightarrow \F _{X/S*}\bB ^{0\prime }\rightarrow \F _{X/S*}\bB ^{1\prime }\rightarrow \R ^1\F _{X/S*}G'\rightarrow 0.
$$
This sequence fits into a commutative diagram
$$
\xymatrix{
0\ar[r]& G^{(p)}\ar[r]\ar[d]& \bB ^{0 (p)}\ar[d]\ar[r]& \bB ^{1 (p)}\ar[d]\ar[r] & 0 &  \\
0\ar[r]& \F_{X/S*}G'\ar[r]& \F _{X/S*}\bB ^{0\prime }\ar[r]&  \F _{X/S*}\bB ^{1\prime }\ar[r]&  \R ^1\F _{X/S*}G'\ar[r]&  0.}
$$
Looking a cokernels of the vertical maps this defines an isomorphism
\begin{equation}\label{E:firstiso}
\R ^1\F _{X/S*}G'\simeq \text{Coker}(\nu ^{\bB ^0}\rightarrow \nu ^{\bB ^1}).
\end{equation}
\end{pg}

\begin{cor}\label{C:4c} The preceding construction defines an isomorphism $\R ^1\F _{X/S*}G'\simeq \nu ^{G'}$.  In particular, the filtration by cohomological degree on $\R \F _{X/S*}G'$ defines a distinguished triangle
\begin{equation}\label{E:triangle2}
\varpi ^G\rightarrow \R \F _{X/S*}G'\rightarrow \nu ^{G'}[-1]\rightarrow \varpi ^G[1].
\end{equation}
\end{cor}
\begin{proof}
Indeed this follows from combining the isomorphism \eqref{E:firstiso} with \ref{C:5}.
\end{proof}

\subsection*{Representability over a field.}

In the case when $S = \Sp (k)$ for a field $k$ of characteristic $p>0$ the above results imply the following:

\begin{thm}\label{T:cohisunipotent} Let $f:X\rightarrow \Sp (k)$ be a proper smooth scheme over a field $k$ of characteristic $p>0$ and let $G/X$ be a finite flat abelian group scheme over $X$ whose Frobenius kernel $G[\F ]$ is finite locally free over $X$.  Then for all $n\geq 0$ the sheaf $\R ^nf^{(p)}_*\nu ^G$ is representable by a unipotent group scheme over $k$.
\end{thm}
\begin{proof}
To see this note the following:
\begin{enumerate}
    \item If $g:Y\rightarrow \Sp (k)$ is a proper morphism and $\mathbf{G}$ is the group scheme underlying a vector bundle $\mls V$ on $Y$ then $\R^ig_*\mathbf{G}$ is representable and unipotent for all $i$.  Indeed this sheaf is represented by the group scheme underlying the vector bundle associated to $\rH ^i(Y, \mls V)$.
    \item If $g:Y\rightarrow \Sp (k)$ is a proper morphism and $\mathbf{G}$ is a group scheme admitting a finite filtration with successive quotients the underlying group schemes of vector bundles on $Y$ then $\R ^ig_*\mathbf{G}$ is representable and unipotent for all $i$.
    \item If $g:Y\rightarrow \Sp (k)$ is a proper morphism and $\mathbf{G}$ is a group scheme over $Y$ such that there exists a finite flat cover $\pi :Y'\rightarrow Y$ such that $\pi ^{-1}\mathbf{G}$ admits a finite filtration with successive quotients the underlying group schemes of vector bundles on $Y'$, then $\R ^ig_*\mathbf{G}$ is representable and unipotent for all $i$.  Indeed for $n\geq 0$ let $g_n:Y_n'\rightarrow \Sp (k)$ denote the $(n+1)$-fold fiber product of $Y'$ over $Y$ so we have a spectral sequence
    $$
    E_1^{pq} = \R ^qg_{p*}\mathbf{G}_p\implies \R^{p+q}g_*\mathbf{G},
    $$
    where $\mathbf{G}_p$ is the restriction of $\mathbf{G}$ to $Y_p'$.  Since the map $Y'_n\rightarrow Y$ factors through $Y'$ for all $n$, the group schemes $\mathbf{G}_p$ admit finite filtrations with successive quotients the underlying abelian groups of vector bundles and therefore by (2) each $E_1^{pq}$ is representable and unipotent.  Taking kernels and cokernels in the spectral sequence preserves representability and unipotence and therefore we conclude that $\R ^ig_*\mathbf{G}$ admits a finite filtration whose successive quotients are representable and unipotent, from which it follows that $\R ^ig_*\mathbf{G}$ is itself representable and unipotent.
\end{enumerate}
The theorem follows from these observations and \ref{P:4.2} (iii), which shows that we can apply (3) with $Y = X^{(p)}$ and $Y'\rightarrow Y$ the finite locally free cover $\F _{X/k}:X\rightarrow X^{(p)}$.
\end{proof}

\subsection*{Frobenius and Verschiebung}

Let $f\colon X\rightarrow S$ be as in \ref{P:basicsetup} and let $G/X$ be a finite type abelian group scheme.  We have maps, called \emph{Frobenius} and \emph{Verschiebung}, 
$$
\F \colon \R f_*G\rightarrow \F _S^{-1}\R f_*G, \ \ V \colon \F _S^{-1}\R f_*G\rightarrow \R f_*G'
$$
defined as follows.

The map $\F$ is obtained by applying $\R f^{(p)}_*$ to the map $\alpha :\R \F _{X/S*}G\rightarrow G^{(p)}$ obtained from the construction in \ref{P:2.8} applied to a resolution of $G$ by smooth group schemes. Equivalently, $\F$ is the map induced by the adjunction map $G\rightarrow \R \psi _*G^{(p)}$. The map $V$ is induced by applying $\R f^{(p)}_*$ to the adjunction map $G^{(p)}\rightarrow \R \F _{X/S*}G'$. The maps $\F$ and $V$ are functorial in the group scheme.

\begin{rem} If $n$ is an integer such that $\R ^nf_*G$ is representable by an algebraic space $U_n/S$ then the map $\F :U_n\rightarrow U_n^{(p)}$ (note that $U_n^{(p)}$ represents $\F _S^{-1}\R ^nf_*G$) induced by the above Frobenius map is the relative Frobenius $\F _{U_n/S}$ of $U_n$.  Indeed the map $\F _{U_n/S}$ is defined in terms of the functor of points as follows.  For an $S$-scheme $g:T\rightarrow S$ and $\alpha \in U_n(T)$ the element $\F _{U_n/S}(\alpha )\in U_n^{(p)}(T)$ is characterized by the commutativity of the diagram
$$
\xymatrix{
T\ar@/_2pc/[dd]_-g\ar[d]_-{\F _{U_n/S}(\alpha )}\ar[r]^-{\F _T}& T\ar[d]^-\alpha \ar@/^2pc/[dd]^-g\\
 U_n^{(p)}\ar[r]^-{\psi _U}\ar[d]& U_n\ar[d]\\
 S\ar[r]^-{\F _S}& S.}
$$
From this and the Yoneda lemma the assertion follows.
\end{rem}

\begin{example}
    In the case of $G = \mmu _p$ we can describe these sheaves as objects of the derived category explicitly. 

    Namely,
    \begin{enumerate}
        \item [(a)] $\mmu _p = [\xymatrix{\mathbf{G}_{m, X}\ar[r]^-p& \mathbf{G}_{m, X}}]$;
        \item [(b)] $\varpi ^{\mmu _p} = [\xymatrix{\F _{X/S*}\mathbf{G}_{m, X}\ar[r]^-{\alpha }&\mathbf{G}_{m, X^{(p)}}}]$;
        \item [(c)] $\nu ^{\mmu _p}[-1]=[\xymatrix{\mathbf{G}_{m, X^{(p)}}\ar[r]^-{\F _{X/S}^*}& \F _{X/S*}\mathbf{G}_{m, X}}].$
    \end{enumerate}
    The sequence \eqref{E:basicsequence} is the one arising from the natural inclusion of (a) into (b).  The sequence \eqref{E:triangle2} is induced by the map of complexes from (b) to the pushforward of (a)
    $$
    \xymatrix{
    \F _{X/S*}\mathbf{G}_{m, X}\ar@{=}[d] \ar[r]^-\alpha & \mathbf{G}_{m, X^{(p)}}\ar[d]^-{\F _{X/S}^*}\\
    \F _{X/S*}\mathbf{G}_{m, X}\ar[r]^-{p}& \F _{X/S*}\mathbf{G}_{m, X}.}
    $$ 
\end{example}

\subsection*{Cohomology over a perfect scheme $S$}

We now specialize to the case when $S$ is a perfect scheme (for example the spectrum of a perfect field).  Let $\epsilon \colon X_\fppf \rightarrow X_\et $ be the projection to the \'etale topos.  The assumption that $S$ is perfect implies that the morphism $\psi \colon X^{(p)}\rightarrow X$ is an isomorphism.

\begin{lem}\label{L:6} Let $G$ be a finite locally free abelian group scheme of height $\leq 1$ on $X$.  Then $\R \epsilon _*\varpi ^G = 0$.
\end{lem}
\begin{proof}
Applying $\R \epsilon _*$ to the exact sequence \ref{E:basicsequence} (which we view as a sequence on $X$ since $\psi $ is an isomorphism), and using the fact that $\nu ^G$ is smooth \ref{C:1}, which implies that $\R ^i\epsilon _*\nu ^G = 0$ for $i>0$, we get a distinguished triangle
$$
\R \epsilon _*G\rightarrow \R \epsilon _*\varpi ^G\rightarrow \epsilon _*\nu ^G\rightarrow \R \epsilon _*G[1].
$$
By taking cohomology of the Begueri resolution of $G$ and using the $\epsilon _*$-acyclicity of smooth group schemes we find that $\R ^i\epsilon _*G = 0$ for $i\neq 0,1$.  It follows that the only possibly nonzero cohomology groups $\R ^i\epsilon _*\varpi ^G$ are for $i=0,1$ and that the pullback map $\R ^1\epsilon _*G\rightarrow \R ^1\epsilon _*\varpi ^G$ is surjective.  Since $X$ is smooth over the perfect $S$ the scheme $X$ is reduced and since $G'$ is infinitesimal this  implies that $\R ^0\epsilon _*\varpi ^G$ is $0$.  By \ref{C:4c} we have a distinguished triangle
$$
\varpi ^G\rightarrow \R \F_{X/S*}G'\rightarrow \nu ^{G'}[-1]\rightarrow \varpi ^G[1],
$$
and therefore applying $\R \epsilon _*$ we see that the natural map $\R ^1\epsilon _*\varpi ^G \rightarrow \R ^1\epsilon _*\R \F_{X/S*}G'$ is injective.  The composition $\R^1\epsilon _*G\rightarrow \R ^1\epsilon _*\varpi ^G \rightarrow \R ^1\epsilon _*\R \F_{X/S*}G'$ is the pullback map along $\F_{X/S}$ which is $0$ by \cite[2.3]{ArtinMilne}.  It follows that $\R ^1\epsilon _*G\rightarrow \R ^1\epsilon _*\varpi ^G$ is $0$ implying that $\R ^1\epsilon _*\varpi ^G = 0$.
\end{proof}

\begin{cor}\label{C:2.16b} With notation as in \ref{L:6} we have $\R \epsilon _*G\simeq \epsilon _*\nu ^G[-1]$.
\end{cor}
\begin{proof}
Since $\nu ^G$ is smooth \ref{C:1} it is acyclic for $\epsilon _*$.  Combined with \ref{L:6} and the distinguished triangle obtained by applying $\R \epsilon _*$ to the sequence \eqref{E:basicsequence} this implies the result.    
\end{proof}

\section{Cohomology of height $1$ group schemes}\label{S:section3}

Let $k$ be a perfect field of characteristic $p>0$ and let 
 $f\colon X\rightarrow S$ be a smooth proper morphism  of finite type $k$-schemes.  Let $G/X$ be a finite locally free group scheme of height $\leq 1$ with associated pair $(\mc V, \rho )$, and consider again the standard diagram \eqref{E:thestandarddiagram}.
The assumption that $S$ and $f$ are smooth implies that the maps $\F _{X/S}$ and  $\psi $ are  piG-covers in the sense of \cite{Hoobler}.

\begin{pg}\label{P:3.1} Since $f$ is smooth and proper the complex $\R f_*\mls V$ is a perfect complex on $S$ \cite[\href{https://stacks.math.columbia.edu/tag/0B6F}{Tag 0B6F}]{stacks-project}. Furthermore, the map $\rho $ induces a morphism
$$
\mathbf{L} \F _S^*\R f_*\mls V\rightarrow \R f_*\mls V,
$$
which we denote by $\R f_*\rho $. 

Let $\Alg _S$ denote the category of rings $A$ with a morphism $\Sp (A)\rightarrow S$ (so if $S= \Sp (R)$ is affine this is the category of $R$-algebras), and let $\mls D(\Ab )$ denote the derived $\infty $-category of abelian groups.

As discussed in \cite[3.9]{BraggOlssonI} we then have a functor
$$
\mls C_{(\R f_*\mls V, \R f_*\rho )}\colon \Alg _S\rightarrow \mls D(\Ab ), \ \ \ A\mapsto \text{Cocone}(\xymatrix{\R f_*\mls V|_A\otimes \mathbf{L} Z\Omega ^1_A\ar[r]^-{C-\R f_*\rho }& \R f_*\mls V|_A\otimes \mathbf{L} \Omega ^1_A}).
$$
By \cite[3.26]{BraggOlssonI} the functor $\mls C_{(\R f_*\mls V, \R f_*\rho )}$ is an fppf hypersheaf.

Consider also the sheaf
$$
\rH _{\R f_*G}\colon \Alg _S\rightarrow \mls D(\Ab ) \ \ (\text{resp.} \rH _{\R f^{(p)}_*\nu ^G}\colon \Alg _S\rightarrow \mls D(\Ab ))
$$
sending $A\in \Alg _S$ to the fppf cohomology $\R \Gamma (X_A, G)$ (resp. $\R \Gamma (X_A^{(p)}, \nu ^G)$).
\end{pg}

The main result of this section is the following.

\begin{thm}\label{T:5.2}
There is a fiber sequence of $\mls D(\Ab )$-valued sheaves
\begin{equation}\label{T:5.2b}
\mls C_{(\R f_*\mls V, \R f_*\rho )}\rightarrow \rH _{\R f_*G}[1]\rightarrow \rH _{\R f^{(p)}_*\nu ^G}.
\end{equation}
\end{thm}

\begin{rem} 
In the case when each $\R ^if_*\mls V$ is a vector bundle on $S$ we can also consider the pairs $(\R ^if_*\mls V, \R ^if_*\rho )$ which correspond under \cite[expos\'e $\text{VII}_{A}$, Remarque 7.5]{SGA31}  to a finite flat group scheme $G_{(\R ^if_*\mls V, \R ^if_*\rho )}$ of height $\leq 1$.  By \cite[3.20]{BraggOlssonI} the functor $\mls C_{(\R ^if_*\mls V, \R ^if_*\rho )}$ is naturally identified with the functor
$$
A\mapsto \R \Gamma (\Sp (A), G_{(\R ^if_*\mls V, \R ^if_*\rho )})[1].
$$
We therefore see that in this case the sheaf $\mls C_{(\R f_*\mls V, \R f_*\rho )}$ admits a finite filtration whose associated graded pieces are represented by shifts of group schemes of height $\leq 1$.
\end{rem}
\begin{proof}
    The fundamental result of Hoobler \cite[3.2]{Hoobler} defines a quasi-isomorphism of complexes on the fppf-site of $X^{(p)}$
    \begin{equation}\label{E:5.3.1}
    \nu ^G\rightarrow \xymatrix{[\V (\psi ^*\mc V\otimes \F _{X/S*}Z\Omega ^1_{X/S})\ar[r]^-{C-\rho }& \V (\psi ^*\mc V\otimes \Omega ^1_{X^{(p)}/S})].}
    \end{equation}

    Let $\Alg ^{\text{sm}}_{S}\subset \Alg _S$ denote the full subcategory of morphisms $\Sp (A)\rightarrow S$ with $\Sp (A)$ smooth over $k$.  By \cite[3.16 and 3.20]{BraggOlssonI} all three functors in \ref{T:5.2b} are Kan extended from the subcategory $\Alg ^{\text{sm}}_S$.   Defining the sequence after base change along $\Sp (A)\rightarrow S$ with $\Sp (A)$ smooth, replacing $X$ by $X_A$, and noting the functoriality of the construction,  it therefore suffices to consider the case when $S$ is smooth over $k$.

\begin{lem} (i) There exists an fppf cover $Y\rightarrow X$ such that the map $X\times _{\F _X, X}Y\rightarrow X^{(p)}\times _{\psi , X}Y\simeq Y^{(p)}$ over $S$ admits a section.  

(ii) For such a cover $Y\rightarrow X$ the restriction of the map $G^{(p)}\rightarrow \F _{X/S*}G'$ to $Y^{(p)}$ is split.

(iii) The natural map 
$$
\text{\rm Coker}(\psi _*G^{(p)}\rightarrow \F _{X*}G')\rightarrow \psi _*\nu ^G
$$
is an isomorphism (note that $\F _X = \psi \circ \F _{X/S}$).
\end{lem}
\begin{proof}
Note that (iii) follows from (ii), since the assertion can be verified fppf-locally on $X$, and (ii) follows from (i) since a section as indicated defines a splitting.  

To prove (i) we may work \'etale locally on $X$ and may therefore assume that $X = \mathbf{A}^d_S$ for some integer $d$.  Let $Y\rightarrow X$ be the cover obtained by taking $p$-th roots of the coordinates of $\mathbf{A}^d$.  Then $Y^{(p)}\rightarrow X^{(p)}$ is isomorphic to $\F _{X/S}\colon X\rightarrow X^{(p)}$ and the desired section is obtained from this  isomorphism $Y^{(p)}\simeq X$ over $X^{(p)}$.
\end{proof}

Consider now the commutative diagram of Hoobler sequences \cite[3.3]{Hoobler}, which we view as a sequence of morphisms of complexes from the two-term complexes in the first two columns to the two-term complexes in the right two columns (so this means that the two-term complexes in the first two columns should be viewed as placed in degrees $-1$ and $0$, and the two-term complexes in the second column should be viewed as in degrees $0$ and $1$)
$$
\xymatrix{
G\ar[r]\ar[d]_-{\text{id}}& \psi _*G^{(p)}\ar[d]\ar[r]^-a& \V (\mc V\otimes f^*(\F_{S*}Z\Omega ^1_S))\ar[d]\ar[r]^-{C-\rho}& \V (\mc V\otimes f^*\Omega ^1_S)\ar[d]\\
G\ar[r]\ar[d]& \F _{X*}G^{\prime }\ar[d]^-{\text{id}}\ar[r]^-b& \V (\mc V\otimes \F _{X*}Z\Omega ^1_X)\ar[r]^-{C-\rho }\ar[d]& \V (\mc V\otimes \Omega ^1_X)\ar[d]\\
\psi _*G^{(p)}\ar[r]& \F _{X*}G^{\prime }\ar[r]^-c& \V (\mc V\otimes \F _{X*}Z\Omega ^1_{X/S})\ar[r]^-{C-\rho}& \V (\mc V\otimes \psi _*\Omega ^1_{X^{(p)}/S}).}
$$
The maps $a$ and $b$ are quasi-isomorphisms by \cite[3.2]{Hoobler} applied to the smooth $k$-schemes $X$ and $S$ respectively.
Since $\nu ^G$ and the vector group schemes on the right of \eqref{E:5.3.1} are all smooth group schemes \ref{C:1}, they are acyclic for the pushforward $\psi _*$. Combining this with (iii) we see that $c$ is also a quasi-isomorphism.

Now the cohomology of the complex $\xymatrix{\V (\mc V\otimes f^*(\F_{S*}Z\Omega ^1_S))\ar[r]^-{\rho -C}& \V (\mc V\otimes f^*\Omega ^1_S)}$, with the terms placed in degrees $0$ and $1$,  is by the projection formula given by $\mls C_{(\R f_*\mls V, \R f_*\rho )}$, the cohomology of the middle row gives $\rH _{\R f_*G}[1]$, and the cohomology of the bottom row is $\rH _{\R f_*^{(p)}\nu ^G}$.  Combining this with the observation that the first two columns define a short exact sequence of complexes we obtain the theorem. 
\end{proof}

\begin{cor}\label{C:1.3ii}
The functor $\rH _{\R f^{(p)}_*\varpi ^G}$ is isomorphic to the functor $\mls C_{(\R f_*\F _X^*\mc V, \R f_*\F _X^*\rho )}[-1]$ attached to the cohomology of the pair $(\F _X^*\mls V, \F _X^*\rho )$ associated to $G'$.
\end{cor}
\begin{proof}
By \ref{C:4c} we have a fiber sequence
$$
\varpi ^G\rightarrow \R \F _{X/S*}G'\rightarrow \nu ^{G'}[-1],
$$
which upon shifting by $1$ and applying $\R f^{(p)}_*$ identifies $\R f^{(p)}_*\varpi ^G[1]$ with the fiber of the map $\R f_*G'[1]\rightarrow \R f^{(p)}_*\nu ^{G'}.$  Appplying \ref{T:5.2} we conclude that $\rH _{\R f^{(p)}_*\varpi ^G}[1]$ is isomorphic to $\mls C_{(\R f_*\F _X^*\mc V, \R f_*\F _X^*\rho )}$.  Applying a shift we obtain the result.
\end{proof}

\subsection{Proof of \ref{T:theoremA}.}\label{P:1.3proof}
In the case when $S = \Sp (k)$ we have 
$$
(\R f_*\mc V, \R f_*\rho )\simeq \oplus _m(\rH ^m(X, \mc V)[-m], \rH ^m(\rho )),
$$
and therefore we find that the fppf-sheafification of the functor
$$
T\mapsto \rH ^n(\mls C_{(\R f_*\mc V, \R f_*\rho )}(T))
$$
is isomorphic to the fppf-sheafification of the functor
$$
T\mapsto \oplus _m\rH ^{n}(T, G_{(\rH ^m(X, \mc V), \rH ^m(\rho ))}[1-m]),
$$
which is simply $G_{(\rH ^{n+1}(X, \mc V), \rH ^{n+1}(\rho ))}$.  From this and taking cohomology in \ref{T:5.2} we obtain statement (i).

Similarly, from \ref{C:1.3ii} we see that the functor $\R ^nf^{(p)}_*\varpi ^G$ is isomorphic to the fppf-sheafification of the functor
$$
T\mapsto \rH ^n(\mls C_{(\R f_*\F _X^*\mc V, \R f_*\F _X^*\rho )}(T)[-1]),
$$
which by the preceding argument is isomorphic to $G_{(\rH ^n(X, \F _X^*\mc ), \rH ^n(\F _X^*\rho ))}$ yielding (ii).  
Finally statement  (iii) is a consequence of (i) and the observation that a perfect scheme is reduced, which implies that the restriction of $G_{(\rH ^n(X, \mc V), \rH ^n(\rho ))}$ to perfect schemes is trivial.
\qed

\section{The flat Artin-Mazur formal groups}\label{S:section9}

\subsection{Generalities}

\begin{pg}
Let $k$ be a perfect field. Let $\Art_k$ be the category of Artinian $k$-algebras. We consider the fppf topology on $(\Art_k)^{\op}$, obtained by restricting the fppf topology on the category of all $k$-schemes. Note that these covers are all finite locally free.   For an object $A\in \Art _k$ we write $A_\red $ for the quotient of $A$ by its nilradical.
\end{pg}

\begin{pg} Given a presheaf $F$ of abelian groups  on the category of $k$-schemes with restriction $\overline F$ to $\Art _k$, let $\overline F_\red $ denote the functor on $\Art _k$ given by
$$
A\mapsto F(A_\mathrm{red}).
$$
There is a natural map
$$
\overline F\rightarrow \overline F_\mathrm{red},
$$
and we denote the kernel by $\widehat F$.  Concretely we have
\[
    \widehat{F}(A)=\ker(F(A)\to F(A_{\red}))
\]
If $F$ is a sheaf in the fppf topology, then so are $\overline F$, $\overline F_\red $, and $\widehat F$.  For a presheaf $F$ of abelian groups we write $F^a$ for the associated sheaf.
\end{pg}

\begin{lem}\label{lem:completions and sheafification}
\begin{enumerate}
\item [(i)] For a presheaf $F$ and $A\in \Art _k$ the map  $F(A)\rightarrow F(A_\red )$ is surjective.
\item [(ii)] The functors $F\mapsto \overline F$, $F\mapsto \overline F_\red $, and   $F\mapsto \widehat F$ commute with fppf sheafification.
\item [(iii)] The functors $F\mapsto \overline F$, $F\mapsto \overline F_{\mathrm{red}}$, and  $F\mapsto\widehat{F}$ from the category of fppf sheaves of abelian groups on the category of $k$-schemes to the category of fppf sheaves on $(\Art_k)^{\op}$ are exact.
\end{enumerate}
\end{lem}
\begin{proof}
Statement (i) follows from the Cohen structure theorem \cite[\href{https://stacks.math.columbia.edu/tag/032A}{Tag 032A}]{stacks-project} which implies that for $A\in \Art _k$ the map $A\rightarrow A_\red$ has a section.

To prove (ii) note that the statement for $\widehat F$ follows from the statements for $\overline F$ and $\overline F_\red $, since sheafification is an exact functor.  To prove (ii) for $\overline F$ (resp. $\overline F_\red $) it suffices to verify the following.
\begin{enumerate}
    \item [(a)] For an object $A\in \Art _k$ and two elements $a, b\in F(A)$ (resp. $F(A_\red)$) with the same image in $F^a(A)$ (resp. $F^a (A_\red)$ there exists a covering $A\rightarrow B$ such that $a$ and $b$ have the same image in $F(B)$ (resp. $F(B_\red)$).
        \item [(b)] For every $A\in \Art _k$ and $\alpha \in F^a(A)$ (resp.  $\alpha \in F^a(A_\red )$) there exists a covering $A\rightarrow B$ in $\Art _k$ and an element $a\in F(B)$ (resp. $F(B_\red)$) mapping to the restriction of $\alpha $ to $B$ (resp. $B_\text{red}$).
\end{enumerate}
 For (a) observe that there exists an fppf-covering $U\rightarrow \Sp (A)$ such that $a$ and $b$ have the same image in $F(U)$ (resp. such that if $r\colon A_\red\rightarrow A$ is a section then $r(a)$ and $r(b)$ have the same image in $F(U)$).  By \cite[0DET]{stacks-project}, there exists an Artinian $k$-algebra $B$ and a finite locally free morphism $\Sp (B)\to \Sp (A)$ which factors through $U\to\Sp (A)$, which implies that $a$ and $b$ have the same image in $F(B)$ (resp. $r(a)$ and $r(b)$ have the same image in $F(B)$ and therefore $a$ and $b$ have the same image in $F(B_\red)$).  Similarly, given $\alpha $ as in (b) there exists an fppf-covering $U\rightarrow \Sp (A)$ such that $\alpha $ (resp. $r(\alpha )$) is in the image $F(U)$.  Choosing a finite flat covering $\Sp (B)\rightarrow \Sp (A)$ which factors through $U$ we then obtained the desired element $a\in F(B)$ (resp. $a\in F(B_\red)$).

For (iii) note first that all the functors are clearly  left exact.  The right exactness of the first two functors follows from a similar argument to the argument for  (ii) using a retraction and the snake lemma. .  Combining this with (ii) and a diagram chase we then obtain the exactness of $F\mapsto \widehat F$.
\end{proof}

\begin{pg}\label{P:4.5}
Let $X$ be a smooth proper scheme over $k$ and let $\mathbf{G}$ be a bounded complex of smooth affine group schemes on $X$. Define  $\Phi^i(X,\mathbf{G})$ and $\Phi ^i_\fl (X, \mathbf{G})$ as in \ref{P:1.2}.
Equivalently, $\Phi^i(X,\mathbf{G})$ is the completion at the identity of the functor $T\mapsto \R^if^{\et}_{T*}\mathbf{G}_{X_T}$ (\'etale cohomology) and $\Phi ^i_\fl (X, \mathbf{G})$ is the completion at the identity of the functor $T\mapsto \R ^if^{\text{fppf}}_{T*}\mathbf{G}_{X_T}$ (fppf cohomology) on the category of $k$-schemes. 
\end{pg}
\begin{pg}\label{P:4.6}
Let $\mathbf{G}^{(n)}:= \mathbf{G}\times _{X, \F_X^n}X$ denote the $n$th Frobenius twist of $\mathbf{G}$ over $X$. Set $\mathbf{G}_n=\ker(\F_{\mathbf{G}/X}^n\colon \mathbf{G}\to\mathbf{G}^{(n)})$. These are (complexes of) finite flat group schemes on $X$, and we have $\widehat{\mathbf{G}}=\varinjlim_n\mathbf{G}_n$ as functors on $\Art _k$.

Note also that if $\mathbf{G}$ is a smooth group scheme over $X$ then the relative Frobenius map $\F_{\mathbf{G}/X}^n\colon \mathbf{G}\rightarrow \mathbf{G}^{(n)}$ is faithfully flat so we have a short exact sequence
$$
0\rightarrow \mathbf{G}_n\rightarrow \mathbf{G}\rightarrow \mathbf{G}^{(n)}\rightarrow 0.
$$
\end{pg}

\begin{example} If $\mathbf{G}=\mathbf{G}_{m}$, then $\mathbf{G}_n=\mmu_{p^n}$ and $\widehat{\mathbf{G}}=\mmu_{p^{\infty}}$ is the sheaf of units killed by a power of $p$.
\end{example}

\begin{prop}\label{prop:isomorphism for AM formal group}
    If $\mathbf{G}$ is a bounded complex of smooth affine group schemes on $X$, then the inclusion $\widehat{\mathbf{G}}\to\mathbf{G}$ induces an isomorphism
    \[
        \varinjlim_n\widehat{\R^if_*\mathbf{G}_n}\xrightarrow{\sim}\Phi^{i}_{\fl}(X,\mathbf{G})
    \]
\end{prop}
\begin{proof}
    Comparing the defining exact sequences for $\mathbf{G}_n$ and $\mathbf{G}_{n+1}$, taking cohomology, and then completing gives a commutative diagram
    \begin{equation}\label{eq:diagram A}
        \begin{tikzcd}
            \widehat{\R^{i-1}f_*\mathbf{G}^{(n)}}\arrow{d}{F}\arrow{r}&\widehat{\R^if_*\mathbf{G}_n}\arrow{r}\arrow{d}&\widehat{\R^if_*\mathbf{G}}\arrow[equals]{d}\arrow{r}{F^n}&\widehat{\R^if_*\mathbf{G}^{(n)}}\arrow{d}{F}\\
            \widehat{\R^{i-1}f_*\mathbf{G}^{(n+1)}}\arrow{r}&\widehat{\R^if_*\mathbf{G}_{n+1}}\arrow{r}&\widehat{\R^if_*\mathbf{G}}\arrow{r}{F^{n+1}}&\widehat{\R^if_*\mathbf{G}^{(n+1)}}
        \end{tikzcd}
    \end{equation}
    Taking completions is exact, so the rows of this diagram are exact sequences of fppf sheaves. If $A$ is an Artinian $k$-algebra, then for $N$ sufficiently large (depending only on the nilpotency index of $A$) the $N$-th power of the absolute Frobenius of $X_A$ factors through $X_{A_{\red}}$. It follows that $\mathbf{G}_{X_A}^{(n)}\to\mathbf{G}_{X_A}^{(n+N)}$ factors through $i_*\mathbf{G}_{X_{A_{\red}}}$, and so for each $j$ the limit of the directed system
    \[
        \ldots\xrightarrow{F}\widehat{\R^{j}f_*\mathbf{G}^{(n)}}\xrightarrow{F}\widehat{\R^{j}f_*\mathbf{G}^{(n+1)}}\xrightarrow{F}\widehat{\R^{j}f_*\mathbf{G}^{(n+2)}}\xrightarrow{F}\ldots
    \]
    is zero. Consider the directed system given by continuing~\eqref{eq:diagram A} in the vertical directions. Because filtered colimits commute with taking completions, we conclude that the colimit of the middle horizontal maps of~\eqref{eq:diagram A} is an isomorphism, which gives the result.
\end{proof}

\subsection*{Proof of \ref{thm:flat Artin Mazur formal group is prorep}}
    As the functors $\R^if_*\mathbf{G}_n$ are representable, which follows from applying  \cite[1.6]{BraggOlssonI} termwise to the complex $\mathbf{G}_n$, the functors $\widehat{\R^if_*\mathbf{G}_n}$ are the completion of a finite type affine group scheme at the identity.  In particular, they are  prorepresentable, and therefore preserve finite limits. It follows formally that $\varinjlim_n\widehat{\R^if_*\mathbf{G}_n}$ preserves finite limits. By a theorem of Grothendieck \cite[Proposition 3.1]{MR1603480}, this is equivalent to being prorepresentable. \qed

\begin{rem} As noted in \ref{R:1.14}, the ring prorepresenting $\varinjlim_n\widehat{\R^if_*\mathbf{G}_n}$ can have infinite-dimensional tangent space and need not be noetherian.
\end{rem}

\subsection{Comparison of $\Phi ^i$ and $\Phi ^i_\fl$}
As above let $f:X\rightarrow \Sp (k)$ be a smooth proper scheme over a perfect field and let $\mathbf{G}$ be a bounded complex of smooth affine group schemes on $X$.

Taking the fppf sheafification gives a map
    \begin{equation}\label{eq:sheafification map}
        \Phi^i(X,\mathbf{G})\to\Phi^i_{\fl}(X,\mathbf{G})
    \end{equation}
    of presheaves on $(\Art_k)^{\op}$. Artin and Mazur observed that this map is an isomorphism if $\R^{i-1}f_*\mathbf{G}$ is formally smooth \cite[Remark 1.9]{MR457458}. For example, if $\mathbf{G}=\mathbf{G}_m$, then because $f_*\mathbf{G}_m=\mathbf{G}_m$, this condition always holds when $i=1$. Note that in this case, the conclusion that $\Phi^1(X,\mathbf{G}_m)$ is already an fppf sheaf could alternatively be deduced from the fact that the functor $\Phi^1(X,\mathbf{G}_m)$ is the completion at the identity of the Picard scheme of $X$. The following results expand on Artin and Mazur's observation.

\begin{prop}\label{prop:relation between etale and fppf formal groups}
    For each $i$, there is a short exact sequence
    \[
        0\to \R^1\epsilon_{*}\Phi^{i-1}_{\fl}(X,\mathbf{G})\to \Phi^i(X,\mathbf{G})\to\Phi^i_{\fl}(X,\mathbf{G})\to 0
    \]
    of presheaves on $(\Art_k)^{\op}$, where the right  map is the map \eqref{eq:sheafification map} and $\epsilon_*$ is the pushforward functor from the category of fppf sheaves on $(\Art_k)^{\op}$ to the category of presheaves on $(\Art_k)^{\op}$.
\end{prop}
\begin{proof}
    If $Z$ is a scheme, let $\vartheta _Z\colon Z_{\fppf}\to Z_{\Et}$ denote the projection from the big fppf topos to the big \'{e}tale topos of $Z$.
    Consider the functor $\Theta=\R f^{\et}_*\circ \R\vartheta_{X*}=\R\vartheta_{S*}\circ \R f_*$. We compute the completion of $\Theta(\mathbf{G})$ in two ways. On the one hand, because $\mathbf{G}$ is smooth, we have $\R^j\vartheta_{X*}\mathbf{G}=0$ for $j\geq 1$, and therefore the completion of $\mc H^i(\Theta(\mathbf{G}))$ is equal to $\Phi^i(X,\mathbf{G})$. On the other hand, we compute using the Grothendieck spectral sequence for the composition of functors $\R\vartheta_{S*}\circ \R f_*$. We claim that for any $t$ and for any $s\geq 2$, the functor $\R^s\vartheta_{S*}\R^tf_*\mathbf{G}$ has trivial completion. Note that this will imply the result, for then after taking completions the spectral sequence will degenerate at $E_2$, and the claimed short exact sequences will follow. To show the claim we first observe that the completion of $\R^s\vartheta_{S*}\R^tf_*\mathbf{G}$ is equal to $\R^s\vartheta_{*}(\widehat{\R^tf_*\mathbf{G}})$. By \ref{prop:isomorphism for AM formal group}, we may write $\widehat{\R^tf_*\mathbf{G}}$ as a filtered colimit of completions of sheaves representable by group schemes, say $\widehat{\R^sf_*\mathbf{G}}=\varinjlim_n \widehat{H}_n$. We have
    \[
        \R^s\vartheta_{*}(\widehat{\R^tf_*\mathbf{G}})=\R^s\vartheta_*(\varinjlim \widehat{H}_n)=\varinjlim\widehat{\R^s\vartheta_{S*}H_n},
    \]
    where the last equality uses \cite[\href{https://stacks.math.columbia.edu/tag/0739}{Tag 0739}]{stacks-project}.
    By  \cite[3.1]{Bhatt}, we have $\R^s\vartheta_{S*}H_n=0$ for $s\geq 2$, which gives the claim.
\end{proof}

\begin{prop}\label{P:10.12}
    For each $i$, the following are equivalent.
    \begin{enumerate}
        \item [(i)] $\Phi^{i-1}_{\fl}(X,\mathbf{G})$ is formally smooth.
        \item [(ii)] $\Phi^i(X,\mathbf{G})$ is an fppf sheaf.
        \item [(iii)] $\Phi^i(X,\mathbf{G})$ is prorepresentable.
    \end{enumerate}
\end{prop}
\begin{proof}
    By Proposition \ref{prop:relation between etale and fppf formal groups} we have $(i)\Rightarrow(ii)\Leftrightarrow(iii)$. Furthermore, the latter two are equivalent to the vanishing of $\R^1\epsilon_*\Phi^{i-1}_{\fl}$. We claim that if $G$ is a formal group, then $\R^1\epsilon_*G=0$ if and only if $G$ is smooth. To see this, note first that if $G_{\inf }:= G/G_\red $ is the local part of $G$ then $\R^1\epsilon_*G=\R^1\epsilon_*G_{\inf}$, using the acyclicity of the smooth $G_\red$ . Thus, it suffices to show that if $G$ is a finite local group scheme, then $\R^1\epsilon_*G=0$ if and only if $G=0$. This follows, for instance, by noting that the functor $\R^1\epsilon _*$ is right exact on the category of finite locally free commutative group schemes \cite[3.1]{Bhatt}, every finite locally free commutative group scheme over a perfect field admits $\aalpha _p$ or $\mmu _p$ as a subquotient, and $\R^1\epsilon_*\mmu_p$ and $\R^1\epsilon_*\aalpha_p$ are nonzero. This gives the remaining implications.
\end{proof}

\begin{rem}
    Many of Artin and Mazur's results on the functors $\Phi^i(X,\mathbf{G}_m)$ are formulated under conditions implying their prorepresentability. It might be interesting to reconsider this theory with the flat Artin--Mazur formal groups $\Phi^i_{\fl}$ replacing the functors $\Phi^i$.
\end{rem}

\begin{rem}
    If $X\to S$ is a smooth proper morphism of schemes of characteristic $p$, it need not be the case that the relative Artin--Mazur formal group $\Phi^i_{\fl}(X/S,\mathbf{G})$ is prorepresentable. An example is given by Ekedahl \cite[Rem. on pg. 101]{MR800174}.
\end{rem}

\section{Review of Cartier modules and Dieudonn\'{e} modules}\label{S:section5}

Before discussing  the Cartier and Dieudonn\'{e} modules of flat cohomology groups in the following sections,   we summarize here  some of the basic theory  that we will need. Our main references are Cartier \cite{MR218361, MR218362}, Fontaine \cite{Fontaine} and Oda \cite{MR241435}. We also recommend Breen's survey \cite{MR563459}.

\subsection{Witt (co)vectors}\label{P:5.1}
Fix a prime $p$. Given a ring $R$, we let $\W(R)$ be the ring of $p$--typical Witt vectors of $R$, which comes equipped with the usual operators $\F$ and $V$. We let $\W_m(R)=\W(R)/V^m\W(R)$ be the ring of Witt vectors of length $m$, so we have $\W(R)=\varprojlim_m\W_m(R)$ and operators $V\colon \W_m\to \W_{m+1}$ and $\F\colon \W_{m+1}\to \W _m$.
 The group of Witt covectors $\CW(R)$ \cite[II.1.5]{Fontaine} of $R$ as a set consists of all tuples $(\dots,a_{-2},a_{-1},a_0)$ of elements of $R$ such that for some $n\geq 0$ the ideal of $R$ generated by the elements $a_{-m}$ for $m\geq n$ is nilpotent. There are group endomorphisms $\F,V$ of the functor $\CW$ defined by $(\dots,a_{-2},a_{-1},a_0)\mapsto(\dots,a_{-2}^p,a_{-1}^p,a_0^p)$ and $(\dots,a_{-2},a_{-1},a_0)\mapsto(\dots,a_{-3},a_{-2},a_{-1})$ respectively. The group of unipotent Witt covectors of a ring $R$ is defined by
    \[
        \CW^u(R)=\varinjlim_V\W_n(R)
    \]
There is a map 
$$
\CW ^u(R)\rightarrow \CW(R)
$$
sending an element $(a_0, \dots, a_{n-1})\in \W_n(R)$ to the covector
$$
(\cdots, 0, 0, a_0, \dots, a_{n-1}),
$$
and it follows immediately from the definition that this induces an inclusion $\CW ^u(R)\hookrightarrow \CW(R)$ identifying $\CW ^u(R)$ with those elements 
 $(\dots,a_{-2},a_{-1},a_0)$ of elements of $\CW(R)$ such that $a_{-m}=0$ for $m$ sufficiently large. If $R$ is reduced, then $\CW^u(R)=\CW(R)$. If $R$ is perfect of characteristic $p$, then $\CW(R)=K(R)/\W(R)$, where $K(R)$ is the field of fractions of $\W(R)$.

\subsection{Dieudonn\'e  modules of formal groups}
  Let $k$ be a perfect field of positive characteristic $p$.  A \textit{formal group} over $k$ is a functor from the category $\Art _k$ of (not necessarily local) Artinian $k$-algebras to abelian groups which is isomorphic to the formal spectrum of a profinite $k$-algebra. A morphism of formal groups is a morphism of group valued functors. A \textit{formal} $p$\textit{-group} over $k$ is a formal group $G$ every section of which is killed by a power of $p$. Equivalently, $G$ is the inductive limit of the kernels of multiplication by $p^n$. If $G$ is a group scheme over $k$, the \textit{formal completion} of $G$ is the restriction of $G$ to the category of Artinian $k$-algebras. Formal completion defines a functor from the category of group schemes over $k$ to the category of formal groups over $k$. Given a formal group $G$, let $G_{\red}\subset G$ be the reduced subgroup and let $G_{\inf}$ be the quotient $G/G_{\red}$. Thus, $G$ is formally smooth if and only if $G=G_{\red}$.
    We let $\widehat{\CW}$ be the formal completion of the restriction of the functor $\CW$ to the category of $k$--schemes. This is a formal $p$-group (Warning: this is not the completion at the identity, and so the notation is inconsistent with previous notation. However, this is the notation used in \cite{Fontaine}).

    If $S$ is a $k$-scheme we can also consider the category of morphisms of $k$-schemes $\Sp (A)\rightarrow S$ with $A\in \Art _k$.  We denote the opposite of this category by $\Art _S$, so there is a faithful forgetful functor $\Art _S\rightarrow \Art _k$. A \emph{formal group over $S$} is a functor from $\Art _S$ to abelian groups.

  \begin{pg}
  Given a formal group  $G$ over $k$ (or more generally a presheaf of abelian groups on the category of Artinian $k$-algebras), the \textit{contravariant Dieudonn\'{e} module} of $G$ is defined by
    \[
        \mathrm{M}(G)=\romanHom(G,\widehat{\CW})
    \]
    where the right  side denotes the group of homomorphisms of presheaves of groups. The group $\mathrm{M}(G)$ has an evident structure of (left) module over the ring $\End(\widehat{\CW})$. There is an inclusion $\W(k)\subset\End(\widehat{\CW})$, corresponding to the action 
    \[
        x\cdot(\ldots,a_{-2},a_{-1},a_0)=(\ldots,\sigma^{-2}(x)a_{-2},\sigma^{-1}(x)a_{-1},xa_0)
    \]
    (this is where we use the assumption that $k$ is perfect). Combined with the endomorphisms $\F,V$ of $\widehat{\CW}$, we find an inclusion $\mathscr{D}_k\subset\End(\widehat{\CW})$ \cite[pg. 80]{Fontaine}. Using this inclusion, we regard $\mathrm{M}(G)$ as a left module over $\mathscr{D}_k$. 

    If $G$ is an abelian  group scheme over $k$, we write $\mathrm{M}(G)$ for the contravariant Dieudonn\'{e} module of the formal completion of $G$.  Note that if $G$ is a smooth group scheme over $k$ an $G_n\subset G$ is defined as in \ref{P:4.6} then $\widehat G = \lim _n G_n$.
    \end{pg}

    \begin{pg}
    A version of the fundamental theorem of Dieudonn\'{e} theory states that the functor $G\mapsto \mathrm{M}(G)$ defines an antiequivalence between the category  of formal $p$-groups which are inductive limits of $p$-groups and the category of profinite $\mathscr{D}_k$-modules (see \cite[II Theorem 1]{Fontaine} and \cite[Remarque, pg. 128]{Fontaine}). Here, a $\mathscr{D}_k$-module is profinite if it is the inverse limit of its quotients which are of finite length over $\W(k)$.
\end{pg}    
 
\begin{rem}
An equivalent construction is given by Oda \cite{MR241435}, who first gives a relatively elementary definition of $\mathrm{M}(G)$ for $G$ a group scheme over $k$ \cite[Definition 3.12]{MR241435}. This definition is extended to the category of inductive limits of $p$-groups by setting $\mathrm{M}(\varinjlim G_n)=\varprojlim \mathrm{M}(G_n)$ \cite[Definition 3.17]{MR241435}.
\end{rem}    
    
\subsection{Covariant Dieudonn\'e theory}\label{P:5.6}
    The association $G\mapsto\mathrm{M}(G)$ is contravariant. There is a covariant version of this theory. Let $\mathrm{M}$ be a left $\mathscr{D}_k$-module. If $\mathrm{M}$ is of finite length over $\W(k)$, then following Oda \cite[Definition 3.5]{MR241435} we define
    \[
        \D(\mathrm{M})=\romanHom_{\W}(\mathrm{M},K/\W(k))
    \]
    where $K$ is the field of fractions of $\W(k)$, regarded as a left $\mathscr{D}_k$-module in the natural way (note that here the action of $\F$ is induced by the action of $V$ on $\mathrm{M}$ and vice-versa). We extend this definition to arbitrary $\mathscr{D}_k$-modules $\mathrm{M}$ by setting $\D(\mathrm{M})=\varinjlim\D(\mathrm{M}/N)$, where the limit is taken over all finite length quotients of $\mathrm{M}$. If $G$ is a formal group over $k$ (or more generally a presheaf of abelian groups on the category of Artinian $k$-algebras), we define the ($V$-\textit{divided}) \textit{covariant Dieudonn\'{e} module} of $G$ to be $\DM(G)=\D(\mathrm{M}(G))$. The most interesting case is when $G$ is a formal group over $k$ which is an inductive limit of $p$-groups, in which case $\mathrm{M}(G)$ is a profinite $\mathscr{D}_k$-module. By \cite[Proposition 3.9]{MR241435}, the functor $\mathrm{D}$ defines an antiequivalence from the category of finite length $\mathscr{D}_k$-modules to itself. It follows formally that $\D$ induces an antiequivalence from the category of profinite $\mathscr{D}_k$-modules to the Ind category of the category of finite $\mathscr{D}_k$-modules. Thus, we obtain a covariant equivalence of categories from the Ind-category of $p$-groups to the Ind-category of the category of finite $\mathscr{D}_k$-modules.

\begin{pg}\label{P:5.5}
    If $G/k$ is an affine group scheme with  Frobenius twist $G^{(p)}$ we then have the Frobenius morphism $\F _G:G\rightarrow G^{(p)}$ and Verschiebung $V_G:G^{(p)}\rightarrow G$.  These morphisms induce maps
    $$
    \DM (\F_G):\DM (G)\rightarrow \DM (G^{(p)}), \ \ \DM (V_G):\DM (G^{(p)})\rightarrow \DM (G).
    $$
By \cite[Proposition 3.13]{MR241435} there is a canonical isomorphism $\DM (G^{(p)})\simeq W(k)\otimes _{\sigma , W(k)}\DM (G)$ and via this isomorphism the map $\DM (V_G)$ is identified with $\F$ and the map $\DM (\F _G)$ is identified with the map $V$.
\end{pg}

\begin{pg}
    This theory is compatible with Cartier duality. If $G$ is a finite abelian group scheme, its Cartier dual is the group scheme 
    \[
        \D(G)=\cHom_{\grp}(G,\mathbf{G}_m)
    \]
    By \cite[Theorem 3.19]{MR241435}, if $G$ is a finite $p$-group scheme, there is a canonical isomorphism $\DM(G)\simeq\mathrm{M}\D(G)$.
    \begin{example}
        We have $\DM(\mmu_p)=\mathscr{D}_k/((1-\F)\mathscr{D}_k+V\mathscr{D}_k)$. That is, $\DM(\mmu_p)\simeq k$ as a $W$-module, with action given by $\F=\sigma$ and $V=0$.
    \end{example}
\end{pg}

\subsection{Cartier theory, curves,  and $p$-typical curves} \cite{MR218361, MR218362, MR563459}]
For an abelian group scheme $G/k$ and $n\geq 1$ let $\C _n(G)$ (resp. $\C (G)$) denote the functor on the category $\Alg _k$ of $k$-algebras associating to $A\in \Alg _k$ the abelian group
$\text{Ker}(G(A[t]/t^n)\rightarrow G(A))$ (resp. $\text{Ker}(G(A[[t]])\rightarrow G(A))$).  Sections of the functor $\C(G)$ are referred to as \emph{curves on $G$}. Observe that both $\C _n(G)$ and $\C(G)$ are sheaves for the fpqc topology on $\Alg _k$.  Note also that $\C (G) = \varprojlim _n\C _n(G)$.

\begin{rem} If $G/k$ is a formally smooth group scheme then the maps $\C (G)(A)\rightarrow \C _n(G)(A)$ are surjective, as are the maps $\C _{n+1}(G)(A)\rightarrow \C _n(G)(A)$.
\end{rem}

As discussed in \cite[\S 2]{MR218362} the groups $\C (G)$ and $\C_n(G)$ have the following additional structures.
\begin{enumerate}
    \item For $a\in k$ the map $k[[t]]\rightarrow k[[t]]$ sending $t$ to $at$ induces maps $[a]\colon \C (G)\rightarrow \C (G)$ and $[a]\colon \C _n(G)\rightarrow \C _n(G)$ (we abuse notation and write $[a]$ for all these maps).
    \item For $m\geq 1$ the map $k[[t]]\rightarrow k[[t]]$ sending $t\mapsto t^m$ induces a map $V_m:\C(G)\rightarrow \C(G)$.  Note that for $m>1$ this map induces a map $k[t]/t^n\rightarrow k[t]/t^{nm}$ and therefore also a map $V_m:\C_n(G)\rightarrow \C _{nm}(G)$.
    \item For $m\geq 1$ there is an operator $\F _m:\C (G)\rightarrow \C (G)$ defined as follows.  For $i=1, \dots, m$ let $u_i\in k[[t_1, \dots, t_m]]$ denote the $i$-th symmetric polynomial in the variables $t_i$ so we have an identification $\text{Spf}(k[[u_1, \dots, u_m]])\simeq (\text{Spf}(k[[t]]))^{\times m}/\Sigma _m$, where $\Sigma _m$ denotes the symmetric group on $m$ letters.    Given $A\in \Alg _k$ and $\gamma :\text{Spf}(A[[t]])\rightarrow G$ the composition
    $$
    \xymatrix{
    (\text{Spf}(A[[t]]))^{\times m}\ar[r]^-{\gamma ^{\times m}}& G^m\ar[r]^-{\text{sum}}& G}
    $$
    factors through a map $\bar \gamma ^{\times m}:\text{Spf}(A[[u_1, \dots, u_m]])\simeq (\text{Spf}(A[[t]]))^{\times m}/\Sigma _m\rightarrow G$, whose precomposition with the diagonal map $\text{Spf}(A[[t]])\rightarrow \text{Spf}(A[[u_1, \dots, u_m]])$ is $\F _m(\gamma )$.
    \item Similarly for $n, m\geq 1$ we have an operator $\F _m:\C _n(G)\rightarrow \C _{\lceil \frac{n}{m}\rceil}(G)$.  For $A\in \Alg _k$ let $J_n\subset A[t_1, \dots, t_m]$ be the ideal of polynomials of degree $\geq n$ and let $I_n\subset A[u_1, \dots, u_m]$ be the ideal of weighted polynomials  of degree $\geq n$, where $u_i$ has weight $i$. Given $\gamma :\Sp (A[t]/t^n)\rightarrow G$ the composition
    $$
    \xymatrix{
    \Sp (A[t_1, \dots, t_m]/J_n)\ar@{^{(}->}[r]& \Sp (A[t_1, \dots, t_m]/(t_1^n, \dots, t_m^n))\ar[r]& G^m\ar[r]^-{\text{sum}}& G}
    $$
    factors through a map $\Sp (A[u_1, \dots, u_m]/I_n)\rightarrow G$ whose precomposition with the diagonal $\Sp (A[u]/u^{\lceil \frac{n}{m}\rceil})\hookrightarrow \Sp (A[u_1, \dots, u_m]/I_n)$ defines $\F _m(\gamma )$.
\end{enumerate}

\begin{rem}\label{R:basics} (i) By definition we have $\C (G) = \varprojlim _n\C _n(G)$.  The projections $\C (G)\rightarrow \C _n(G)$ are compatible with the operators $V _m$ and $\F _m$.

(ii) If $G/k$ is a smooth group scheme then $\C (G)\rightarrow \C_n(G)$ is surjective, and identifies $\C _n(G)$ with the topological quotient of $\C (G)$ by the images of $V_m$ for $m\geq n$.  This implies, in particular, that for a smooth group scheme $G$ the formulas (2)-(7) in \cite[\S 2]{MR218362} hold for $V_m$ and $\F_m$ on $\C _n(G)$.   More generally, if $G/k$ is a finite flat commutative group scheme, then there is a short exact sequence
$$
0\rightarrow G\rightarrow \bB ^0\rightarrow \bB ^1\rightarrow 0,
$$
with $\bB ^i$ smooth group schemes (see for example \cite[2.2.1]{Begueri}).  It follows that we have inclusions $\C _n(G)\hookrightarrow \C _n(\bB ^0)$ compatible with $\F _m$ and $V_m$.  From this and the smooth case we conclude that the formulas (2)-(7) in \cite[\S 2]{MR218362} also hold for $G/k$ finite and flat.  The formulas likely hold in general, but this observation suffices for what follows. 

(iii) The functors $\C $ and $\C _n$ are left exact. 
\end{rem}

\begin{defn}[{\cite[\S 4]{MR218362}}]\label{D:5.13}
The \emph{subfunctor of $p$-typical curves} $\uTC (G)\subset \C (G)$ (resp. $\uTC _n(G)\subset \C _{p^n}(G)$; note the reindexing of the subscripts) is defined to be the intersection of the kernels of $\F _m$ for $m>1$ and $(m, p) = 1$.   We write $\TC (G)$ (resp. $\TC _n(G)$) for $\uTC (G)(k)$ (resp. $\uTC _n(G)(k)$).
\end{defn}

\begin{rem} By property (4) in \cite[\S 2]{MR218362} $\uTC $ and $\uTC _n$ can also be defined as the intersection of the kernels of the operators $\F _\ell $ for primes $\ell \neq p$.  
\end{rem}

\begin{rem} Property (6) in \cite[\S 2]{MR218362} implies that the operators $\F _p$ and $V_p$ induce operators on $\uTC $ and $\uTC _n$, and therefore also on $\TC$ and $\TC_n$,  which we henceforth denote simply by $\F $ and $V$.  Note that with our indexing conventions these are maps $V:\uTC _n(G)\rightarrow \uTC _{n+1}(G)$ and $\F :\uTC _{n+1}(G)\rightarrow \uTC _n(G)$.
\end{rem}

\begin{pg}\label{P:operators}
There is a splitting of the inclusion $\uTC (G)\hookrightarrow \C (G)$ provided  by the projection operator  $\pi :\C (G)\rightarrow \uTC (G)$ given by the formula
\begin{equation}\label{E:operator}
\sum _{m, (m, p) = 1}\frac{\mu (m)}{m}V_mF_m,
\end{equation}
where $\mu (m)$ is the Mobius function (see \cite[\S 4]{MR218362}).
\end{pg}
\begin{lem}\label{L:5.14} 
Let $A\in \Art _k$ be an Artinian $k$-algebra.

(i)  $\uTC (G)(A) = \varprojlim _n\uTC _n(G)(A)$.

(ii)  If $G/k$ is a smooth group scheme then the map $\uTC (G)(A)\rightarrow \uTC _n(G)(A)$ is surjective and identifies $\uTC _n(G)(A)$ with the quotient of $\uTC (G)(A)$ by the image of $V^n$.
\end{lem}
\begin{proof}
    The first statement is immediate from the definitions.  For the second statement, note that if $\gamma \in \uTC _n(G)(A)$ then by \ref{R:basics} (ii) we can lift $\gamma $ to $\C (G)(A)$ and then apply the operator \eqref{E:operator} to get a lifting in $\uTC (G)(A)$.  Therefore the map $\uTC (G)(A)\rightarrow \uTC _n(G)(A)$ is surjective.  Its kernel is the intersection of $\uTC (G)(A)$ with the images of the operators $V_m$ for $m\geq p^n$ by \ref{R:basics} (ii).   Let $\alpha $ be an element in this intersection over  $A$.  Then we can write 
    $$
    \alpha = V_{p^n}(\beta )+ (\text{terms of the form $V_\ell (\epsilon )$ with $(\ell, p) = 1$}).
    $$
    Applying $\pi $ to such an expression and using that $\pi (\alpha ) = \alpha $ and $\pi V_{p^n} = V_{p^n}\pi $, we see that it suffices to show that $\pi V_\ell = 0$ for primes $\ell \neq p$.   This follows from the discussion in \cite[\S 4, second paragraph]{MR218362} wherein it is argued that every element of $\C (G)(A)$ admits a unique expression of the form $\sum _{m, (m, p)=1}V_m\gamma _m$, with $\gamma _m$ a $p$-typical curve.  Moreover, the projection $\pi $ in this description sends such a sum to $\gamma _1$.
\end{proof}
\begin{example}\label{E:an example}
By \cite[3.2]{MR563459} we have $\TC (\mathbf{G}_m)\simeq \W (k)$, and therefore 
$$
\TC _n(\mathbf{G}_m)\simeq \TC (\mathbf{G}_m)/V^n\TC (\mathbf{G}_m)\simeq \W _n(k).
$$
\end{example}

\subsection{Variant for formal groups}
There is a variation of the preceding discussion for a formal group $G$, replacing $\Alg _k$ by $\Art _k$.  For an Artinian ring $A$ we define as above $\fC_n(G)(A)$ to be the kernel of the map $G(A[t]/(t^n))\rightarrow G(A)$, noting that $A[t]/(t^n)$ is also an Artinian $k$-algebra.  Then $\fC(G)(A)$ is defined as $\lim _n \fC _n(G)(A)$, and we define $\ufTC (G)\subset \fC(G)$ using the same method as above, where now we are considering functors on $\Art _k$.  We still write simply $\TC (G)$ for $\ufTC (G)(k)$.

Note that for an abelian  group scheme $G/k$ we have $\fC (\widehat G) = \widehat {\mathbf{C}(G)}$ and $\ufTC (\widehat G ) =\widehat {\uTC(G)}$, and evaluating on $k$ we have $\TC (\widehat G) = \TC (G)$ (so there is no ambiguity in the notation).

\subsection{Comparison of $\TC (-)$ and $\DM (-)$.}
Let $\widehat{\W}$ be the completion of the group scheme $\W$ at the origin. Explicitly, for $A\in \Alg _k$ the group $\widehat{\W}(A)$ consists of tuples $(a_0,a_1,\dots)$ of nilpotent elements of $A$ such that $a_i=0$ for all $i$ sufficiently large.  By \cite[Th\'eor\`eme 1]{MR218362} there is a canonical isomorphism of functors
\begin{equation}\label{E:functoriso}
\TC (-)\simeq \text{Hom}_{\fgrp}(\widehat W, -)
\end{equation}
on the category $\fgrp$ of commutative formal groups.  Furthermore, the functor $\widehat W$ comes equipped with operators $V$ and $\F$ which induce the corresponding operators on $\TC (-)$ (note that $V$ induces $\F$ on $\TC (-)$ and vice versa; see loc. cit.).

\begin{pg}
Following \cite{MR0354694} consider now a finite flat commutative group scheme $G/k$, and let 
$$
0\rightarrow G\rightarrow \bB ^0\rightarrow \bB ^1\rightarrow 0
$$
be a resolution by smooth group schemes with induced sequence of formal groups (where we somewhat abusively also write simply $G$ for the associated formal group)
$$
0\rightarrow G\rightarrow \widehat \bB ^0\rightarrow \widehat \bB ^1\rightarrow 0.
$$
  Applying $\text{Hom}_{\fgrp}(\widehat W, -)$ to this sequence we then get an exact sequence
$$
0\rightarrow \TC (G)\rightarrow \TC (\bB ^0)\rightarrow \TC (\bB ^1)\rightarrow \text{Ext}^1_{\fgrp}(\widehat W, G),
$$
where $\text{Ext}^1_{\fgrp}(\widehat W, G)$ denotes the group of extensions of commutative formal groups.  By \cite[Theorem 4.2]{MR0354694} the image of $\TC (\bB ^1)$ in $\text{Ext}^1_{\fgrp}(\widehat W, G)$ is independent of the choice of resolution and canonically identified with $\DM (G)$.  Furthermore, as noted in \cite[Lemma 4.1]{MR0354694} we have $\TC (G) = 0$ and $V:\TC (\bB ^i)\rightarrow \TC (\bB ^i)$ is injective.  For every $n\geq 1$ we therefore get a commutative diagram
$$
  \xymatrix@!R{
  & {0} \ar[r]   & {0} \ar[r]   & {\DM (G)[V^n]}
                \ar@{-}`r[d]`[d][d] 
                                                                               & \\
0 \ar[r]  & \TC (\bB ^0)    \ar[d]_-{V^n}\ar[r]    & \TC (\bB ^1)\ar[d]_-{V^n}  \ar[r]      & \DM (G) \ar[d]_-{V^n}\ar[r]
                 \ar@{}+<0.6cm,0cm>="p1"  
                                                                               & 0 \\
0 \ar[r]        & \TC (\bB ^0) \ar[r]
                 \ar@{}[l]+<1cm,0cm>="p2" 
                 \ar`_l[l]+<1.03cm,0cm>`[d]`[d][d] 
                               & \TC (\bB ^1) \ar[d]\ar[r]   & \DM (G)\ar[r]        & 0 \\
          & {\TC _n(\bB ^0)} \ar[r] & {\TC _n(\bB ^1)} \ar[r] & {\DM (G)/V^n\DM (G)} \ar[r] & 0 \\
\ar"1,2";"2,2"   \ar"1,3";"2,3"     \ar"1,4";"2,4"
\ar"2,2";"3,2"   \ar"2,3";"3,3"     \ar"2,4";"3,4"
\ar"3,2";"4,2" \ar"3,3";"4,3" \ar"3,4";"4,4"
\ar@{-}"p1";"p2"|!{"2,3";"3,3"}\hole
}
$$
and since $\TC _n(-)$ is left exact by definition this gives an isomorphism
$$
\DM (G)[V^n]\simeq \TC _n(G)\simeq \text{Ker}(\TC _n(\bB ^0)\rightarrow \TC _n(\bB ^1)).
$$
Proceeding as in \cite[Proof of Lemma 4.1]{MR0354694} one sees that this isomorphism is independent of the choice of resolution.
\end{pg}
\begin{pg}
    This argument also gives an interpretation of $\DM (G)/V^n\DM (G)$ as follows.  Let $\Alg _{k, \fppf}$ (resp. $\Alg _{k, \et }$) be the site given by $\Alg _k$ with the fppf topology (resp. big \'etale topology), and let 
    $$
    \epsilon :\Alg _{k, \fppf }^{\sim }\rightarrow \Alg _{k, \et}^{\sim }
    $$
    be the induced morphism of topoi.  Since smooth group schemes are acyclic for $\R \epsilon _*$,  for any $C\in \Alg _k$ we have 
    $$
    (\R ^1\epsilon _*G)(C) = \text{Coker}(\bB ^0(C)\rightarrow \bB ^1(C)).
    $$
    For $A \in \Alg _k$ we can apply this with $C$ either $A[[t]]$ or $A[t]/t^n$ and get isomorphisms
    $$
    \uTC (\R ^1\epsilon _*G)(A)\simeq \text{Coker}(\uTC (\bB ^0)(A)\rightarrow \uTC (\bB ^1)(A)), 
    $$
    $$\uTC _n(\R ^1\epsilon _*G)(A)\simeq \text{Coker}(\uTC _n(\bB ^0)(A)\rightarrow \uTC _n(\bB ^1)(A)).
    $$
    In particular, we obtain an isomorphisms
    $$
    \TC (\R ^1\epsilon _*G)\simeq \DM (G), \ \  \TC _n(\R ^1\epsilon _*G)\simeq \DM (G)/V^n\DM (G).
    $$
    As in \cite[Proof of Lemma 4.1]{MR0354694} these isomorphisms are independent of the choice of resolutions.

    We can generalize these isomorphisms as follows.
\end{pg}

    \begin{prop}\label{prop:DM and CT relation}
        Let $G$ be a formal $p$-group. There are canonical isomorphisms
        \[
            \TC_n(G)\simeq \DM(G)[V^n]\hspace{1cm}\mbox{and}\hspace{1cm}\TC_n(\R^1\epsilon_*G)\simeq\DM(G_{\inf})/V^n
        \]
    \end{prop}
    
 \begin{rem}
 Here $\R^1\epsilon _*G$ denotes the pushforward from fppf site of $\Art _k$ to the \'etale site. If $G$ is a finite flat group scheme, then this notation is ambiguous since we can consider the pushforward from $\Alg _k$ or $\Art _k$.  However, using a resolution by smooth group schemes as above one sees that $\R ^1\epsilon _*G$ on $\Art _k$ is the restriction of the corresponding object over $\Alg _k$.
 \end{rem}
    
    \begin{proof}
To prove the first isomorphism note  that by the discussion in \ref{P:5.5} and the fact that $\DM$ is an exact functor we have
$$
\DM (G)[V^n] = \DM (G[\F ^n]),
$$
and by definition \ref{D:5.13} we  have $\TC_n(G)=\TC_n(G[\F^n])$.  It will therefore suffice to prove the statement under the assumption that $G$ is finite locally free which reduces the first statement to the case already shown.  

The second isomorphism likewise follows from the preceding calculations: 
 Smooth formal groups are acyclic for $\epsilon_*$, so we have $\R^1\epsilon_*G=\R^1\epsilon_*G_{\inf}$, which reduces the second isomorphism to the finite flat case already shown. 
    \end{proof}
    

    \begin{cor}\label{cor:DM and CT for connected formal group}
        If $G$ is a connected formal group, then there is a canonical isomorphism $\DM(G)\simeq\varinjlim_V\TC_n(G)$. Furthermore, we have
        \[
            \DM(G_{\red})\simeq\varinjlim_V\TC(G)/V^n=\TC(G)[V^{-1}]/\TC(G)\hspace{1cm}\mbox{and}\hspace{1cm}\DM(G_{\inf})\simeq\TC(\R^1\epsilon_*G)
        \]
    \end{cor}
    \begin{proof}
        Using \ref{prop:DM and CT relation}, we have 
        \[
            \varinjlim_V\TC_n(G)=\varinjlim_n\DM(G)[V^n]=\varinjlim_n\DM(G[F^n])=\DM(\varinjlim_nG[F^n])=\DM(G)
        \]
        Here, the transition maps in the second directed system are the inclusions $\DM(G)[V^n]\subset\DM(G)[V^{n+1}]$ (that these are indeed the correct maps follows from examining the isomorphism of \ref{prop:DM and CT relation}). This gives the first statement. For the first displayed isomorphism, note that  the inclusion $G_{\red}\subset G$ induces an isomorphism $\TC(G_{\red})=\TC(G)$ (since $k[[t]]$ is reduced $G$ and $G_\red $ have the same curves). Thus we may assume that $G$ is itself smooth, in which case  $\TC(G)/V^n\simeq\TC_n(G)$ \ref{L:5.14} (ii). From this the first displayed isomorphism follows.
        
        The last isomorphism follows from \ref{prop:DM and CT relation}, because the inverse system $\varprojlim_n\TC_n(\R^1\epsilon_*G)\simeq\varprojlim_n\DM(G_{\inf})/V^n$ is eventually constant with value $\DM(G_{\inf})$.
    \end{proof}
    
    \begin{example}
        We have $\R^1\epsilon_*\mmu_{p}=\mathbf{G}_m/\mathbf{G}_m^{\times p}$. It follows that $\TC(\R^1\epsilon_*\mmu_p)=\W(k)/p\W(k)=k$, with $V=0$ and $F$ an isomorphism.
    \end{example}
    
    \begin{example}
        Consider $G=\widehat{\mathbf{G}}_a$ (the completion at the identity). We have $\TC(\widehat{\mathbf{G}}_a)=k_{\sigma}[[V]]=\prod_{n\geq 0}kV^n$, with $F=0$. On the other hand, $\widehat{\mathbf{G}}_a=\varinjlim \widehat{\mathbf{G}}_a[F^n]=\varinjlim \alpha_{p^n}$, so $\DM(\widehat{\mathbf{G}}_a)=\varinjlim_V(k[V]/V^n)=k_{\sigma}((V))/k_{\sigma}[[V]]=V^{-1}k_{\sigma}[V^{-1}]$ with $F=0$.
    \end{example}

\subsection{$\DM(G)$ over a general base scheme}\label{P:5.27}

    The descriptions of the Dieudonn\'{e} theory (both contravariant and covariant) as defined above required $k$ to be perfect. However, the Cartier module $\TC$ makes sense more generally, and we can use this to define $\DM (-)$ over more general base schemes (this idea goes back at least to Oort \cite{MR0354694}).

    Namely, for a scheme $S/k$ define $\Alg _S$ as in \ref{P:3.1}.  We can then restrict the functors $\uTC (G)$ , $\C_n(G)$,  and $\uTC _n(G)$ to this category.  We denote the resulting sheaves on $\Alg _S$ by $\uTC _S(G)$, $\C_{n, S}(G)$, and $\uTC _{n, S}(G)$.   Define $\TC (G)(S)$ and $\TC _n(G)(S)$ to be the global sections of $\uTC _S(G)$ and $\uTC _{n, S}(G)$. 
   
    Using this and the computations of \ref{cor:DM and CT for connected formal group}, we can define a covariant Dieudonn\'{e} theory for an affine group scheme  $G$ over $S$ by setting $\DM_S(G)=\varinjlim_V\TC_{n,S}(G)$.  It will also be useful to consider the sheaf version of this -- namely, define $\uDM _S(G):= \varinjlim _V\uTC _{n, S}(G)$.

If $\mathbf{G}$ is a complex of smooth affine  group schemes over $X$, we define $\uTC_X(\mathbf{G})$, $\C _{n, X}(\mathbf{G})$,  and $\uDM_X(\mathbf{G})$ by applying the functors $\uTC_X$, $\C _{n, X}$,  and $\uDM_X$ termwise.

    We note two special cases. If $G$ is a smooth group scheme over $S$, then we have $\DM_S(G)=\varinjlim_V\TC_S(G)/V^n$. If $G$ is a flat local group scheme over $S$, we may compute $\R^1\epsilon_*G$ by locally embedding $G$ in a smooth formal group over $S$, and so define $\TC_S(\R^1\epsilon_*G)$. We have $\DM_S(G)=\TC_S(\R^1\epsilon_*G)$. By \ref{cor:DM and CT for connected formal group}, these definitions agree with our earlier definitions when they may be compared.
    

\section{Cartier--Dieudonn\'{e} modules of the flat Artin--Mazur formal groups}\label{S:section12}

We now compute $\TC$ and $\DM$ for the flat Artin--Mazur formal groups. Let $X$ be a smooth proper scheme over a perfect field $k$.  For each $i$ the cohomology group $\rH ^i(X,\uTC_X(\mathbf{G}))$ has a natural Cartier module structure, induced by the maps $\F$ and $V$ on $\uTC_X(\mathbf{G})$. Similarly, $\rH ^i(X,\DM_X(\mathbf{G}))$ has a natural $\mathscr{D}_k$ module structure.

\begin{thm}\label{thm: DM and CT for Phi^i}
    Let $\mathbf{G}$ be a bounded complex of smooth affine group schemes over $X$. 
    For each $i$, there are canonical isomorphisms
    \begin{align*}
        \TC(\Phi^i(X,\mathbf{G}))&\simeq \rH ^{i}(X,\uTC_X(\mathbf{G})), \\ 
        \C_n(\Phi^i(X,\mathbf{G}))(k)&\simeq \rH ^{i}(X,\C_{n, X}(\mathbf{G})),\\\TC_n(\Phi^i(X,\mathbf{G}))&\simeq \rH ^{i}(X,\uTC_{n, X}(\mathbf{G})),\\
        \TC(\Phi^i_{\fl}(X,\mathbf{G}))&\simeq \rH ^i(X,\uTC_X(\mathbf{G}))/V\mathrm{-tors}\\
        \DM(\Phi^i_{\fl}(X,\mathbf{G}))&\simeq \rH ^i(X,\uDM_X(\mathbf{G})).
    \end{align*}
\end{thm}
\begin{rem}
 (a) The first isomorphism is due to Artin and Mazur \cite[2.13]{MR457458}, but we include it in the statement for completeness.

 (b) The computation of $\TC(\Phi^i_{\fl})$ for $\mathbf{G} = \mathbf{G}_m$ was already shown by Ekedahl \cite[Proposition 8.1]{MR800174}.
\end{rem}
\begin{proof}
    To ease notation, write $\Phi^i_{\fl}=\Phi^i_{\fl}(X,\mathbf{G})$ and $\Phi^i=\Phi^i(X,\mathbf{G})$. 
    
    As noted in the remark, the first isomorphism is \cite[2.13]{MR457458}.
    
    For the second isomorphism, we proceed by induction on $n$.   By definition we have
    $$
    \mathbf{C}_n(\Phi ^i(X, \mathbf{G}))(k) = \text{Ker}(\rH ^i(X_{k[t]/(t^n)}, \mathbf{G})\rightarrow \rH ^i(X, \mathbf{G}),
    $$
    where the cohomology is taken with respect to the \'etale topology (since the terms of $\mathbf{G}$ are smooth), and $\rH ^i(X, \mathbf{C}_{n, X}(\mathbf{G}))$ can be identified with the cohomology of the complex of sheaves on the \'etale site of $X$ which to an \'etale morphism $\Sp (A)\rightarrow X$ associates $\text{Ker}(\mathbf{G}(A[t]/(t^n))\rightarrow \mathbf{G}(A))$.  Now the retraction $A\rightarrow A[t]/(t^n)$ splits the surjection $G(A[t]/(t^n))\rightarrow G(A)$, and similarly we have a decomposition
    $$
        \rH ^i(X_{k[t]/(t^n)}, \mathbf{G})\simeq \mathbf{C}_n(\Phi ^i(X, \mathbf{G}))(k) \oplus \rH ^i(X, \mathbf{G}).
     $$
    The second isomorphism therefore follows from noting that the natural map
    $$
    \rH ^i(X_{k[t]/(t^n)}, \mathbf{G})\rightarrow \rH ^i(X, (A\mapsto \mathbf{G}(A[t]/(t^n))))
    $$
    is an isomorphism, by the invariance of the \'etale site under infinitesimal thickenings.
    
    The third isomorphism follows from the second, by noting that the isomorphism is compatible with the operators in \ref{P:operators}.

    To get the fifth isomorphism,
    consider the short exact sequence
    \begin{equation}\label{eq:SES of presheaves}
        0\to \R^1\epsilon_{*}\Phi^{i-1}_{\fl}\to \Phi^i\to\Phi^i_{\fl}\to 0
    \end{equation}
    of presheaves produced in Proposition \ref{prop:relation between etale and fppf formal groups}. Smooth formal groups are acyclic for $\R\epsilon_*$, so $\R^1\epsilon_*\Phi^{i-1}_{\fl}=\R^1\epsilon_*\Phi^{i-1}_{\fl,\inf}$. Applying $\TC_n$ we obtain a short exact sequence (right exactness follows from the fact that \eqref{eq:SES of presheaves} is an exact sequence of presheaves)
    \[
        0\to \TC_n(\R^1\epsilon_{*}\Phi^{i-1}_{\fl,\inf})\to \TC_n(\Phi^i)\to\TC_n(\Phi^i_{\fl})\to 0
    \]
    By Proposition \ref{prop:DM and CT relation} and the above identification of $\TC_n(\Phi^i)$, this sequence is isomorphic to the sequence
    \[
        0\to \DM(\Phi^{i-1}_{\fl,\inf})/V^n\to \rH ^i(X,\uTC_{X,n}(\mathbf{G}))\to \DM(\Phi^i_{\fl}[F^n])\to 0
    \]
    Now take the direct limit over $n$. The resulting left  term is $\varinjlim_{V}\DM(\Phi^{i-1}_{\fl,\inf})/V^n$. As $\DM(\Phi^{i-1}_{\fl,\inf})$ is element-wise  killed by $V^n$ for some sufficiently large $n$ (since $\Phi^{i-1}_{\fl,\inf}$ is local \cite[3.14]{MR241435}), this limit vanishes. Furthermore, by \ref{prop:isomorphism for AM formal group} we have $\varinjlim_n\Phi^i_{\fl}[F^n]=\Phi^i_{\fl}$. This gives the fifth claimed isomorphism.
    
    Finally, we construct the fourth isomorphism. Consider the exact sequence
    \begin{equation}\label{eq:SES BBBB}
        0\to \TC(\R^1\epsilon_{*}\Phi^{i-1}_{\fl,\inf})\to \TC(\Phi^i)\to\TC(\Phi^i_{\fl})\to 0
    \end{equation}
    given by applying $\TC$ to~\eqref{eq:SES of presheaves}. 
    
    There is no $V$-torsion in $\TC (\Phi ^i_{\fl })$.  This is because the map $k[[t]]\rightarrow k[[t]]$ sending $t$ to $t^{p^m}$ is an fppf cover, and this map induces $V_{p^m}$ on $\C (\Phi ^i_{\fl })$ and therefore $V^m$ on $\TC (\Phi ^i_{\fl })$.  On the other hand, $\Phi ^i_{\fl }$ is an fppf sheaf so restriction along an fppf cover is injective.
    
    By \ref{cor:DM and CT for connected formal group} we have $\TC (\R ^1\epsilon _*\Phi ^{i-1}_{\fl, \inf})\simeq \DM (\Phi ^{i-1}_{\fl, \inf})$.  Since $\Phi ^{i-1}_{\fl, \inf}$ is infinitesimal it follows $\TC (\R ^1\epsilon _*\Phi ^{i-1}_{\fl, \inf})$  is $V$-torsion.

    Thus,~\eqref{eq:SES BBBB} is isomorphic to the short exact sequence
    \[
        0\to \rH ^i(X,\uTC_{X}(\mathbf{G}))[V^{\infty}]\to \rH ^i(X,\uTC_{X}(\mathbf{G}))\to \rH ^i(X,\uTC_{X}(\mathbf{G}))/V\mathrm{-tors}\to 0
    \]
    In particular, this gives the second claimed isomorphism.
\end{proof}

\subsection{The case of $\mathbf{G}_m$.}

\begin{pg}
Let $\W\mathscr{O}_X$ be the Zariski sheaf on $X$ which sends an affine open $U=\Sp (R)$ to $\W(R)$. Following the notation of Illusie \cite{Ill79}, we set
\[
    \BW\mathscr{O}_X=\varinjlim_V\W\mathscr{O}_X\hspace{1cm}\CW\mathscr{O}_X=\varinjlim_V\W_n\mathscr{O}_X
\]
We have a short exact sequence
\begin{equation}\label{eq:W, BW, CW SES}
    0\to \W\mathscr{O}_X\xrightarrow{\varepsilon} \BW\mathscr{O}_X\xrightarrow{\tau} \CW\mathscr{O}_X\to 0
\end{equation}
and natural identifications $\uTC_X(\mathbf{G}_{m,X})=\W\mathscr{O}_X$ and $\DM_X(\mathbf{G}_{m,X})=\CW\mathscr{O}_X$ (see \ref{E:an example} and \ref{cor:DM and CT for connected formal group}). If $C$ is a sheaf on $X$ and $f\colon C\to C$ is an endomorphism, we will write $C(f)$ for the complex $[C\xrightarrow{f}C]$, where the first term is placed in degree 0. 
\end{pg}

\begin{cor}\label{cor:DM and TC for Phi, G_m case}
    Let $X$ be a smooth proper scheme over a perfect field $k$. For each $i$, there are canonical isomorphisms
    \begin{align*}
        \TC(\Phi^i(X,\mathbf{G}_m))&\simeq \rH ^{i}(X,\W\mathscr{O}_X)&
         \DM(\widehat{\R^if_*\mmu_{p^n}})&\simeq \rH ^i(X,\CW\mathscr{O}_X(p^n))\\
        \TC(\Phi^i_{\fl}(X,\mathbf{G}_m))&\simeq \rH ^i(X,\W\mathscr{O}_X)/V\mathrm{-tors}&
        \DM(\Phi^i_{\fl}(X,\mathbf{G}_m))&\simeq \rH ^i(X,\CW\mathscr{O}_X)
    \end{align*}
\end{cor}
\begin{proof}
    This is a special case of \ref{thm: DM and CT for Phi^i}, with the additional observation that $\mmu _{p^n}$ is represented by the complex $p^n\colon \mathbf{G}_m\rightarrow \mathbf{G}_m$ and therefore has $\DM _X(\mmu _{p^n})\simeq \CW\mathscr{O}_X(p^n)$ (note also that $\Phi ^i_\fl (X, [\xymatrix{\mathbf{G}_m\ar[r]^-{p^n}& \mathbf{G}_m}])\simeq \widehat {\R ^if_*\mmu _{p_n^n}}$).
\end{proof}

\section{The case of $\mmu _{p^n}$}

Let $f\colon X\rightarrow \Sp (k)$ be a smooth proper scheme over a perfect field $k$.  Let $\sigma :\Sp (k)\rightarrow \Sp (k)$ be the isomorphism induced by the Frobenius map on $k$, so for each $n\geq 1$ the diagram \eqref{E:thestandarddiagram} has the form
$$
\xymatrix{
X\ar[rd]^-f\ar[r]^-{\F ^n_{X/k}}\ar@/^2pc/[rr]^-{\F ^n_X}& X^{(p^n)}\ar[d]^-{f^{(p^n)}}\ar[r]^-{\pi _n}& X\ar[d]^-f\\
& \Sp (k)\ar[r]^-{\sigma ^n}& \Sp (k).}
$$
Though the maps $\sigma ^n$ and $\pi _n$ are isomorphisms, it will be useful to keep track of the various twists involved.

\subsection{The extended Artin--Mazur formal group}
Let $\mmu _{p^\infty }$ denote the functor $\varinjlim \mmu _{p^n}$.

The \textit{extended Artin--Mazur formal group in degree} $i$ is the functor on $\Art _k$
\[
    \Psi^i:=\R^if_*\mmu_{p^{\infty}}=\varinjlim_n\R^if_*\mmu_{p^n}
\]
The functors $\R^if_*\mmu_{p^n}$ are representable, so $\Psi^i$ is a colimit of formal groups. By Proposition \ref{prop:isomorphism for AM formal group}, the connected component of the identity $(\Psi^i)^{\circ}\subset\Psi^i$ is the flat Artin--Mazur formal group $\Phi^i_{\fl}$. Note that our $\Psi^i$ is slightly different from the ``enlarged'' functor $\Psi^i$ considered by Artin and Mazur \cite[IV]{MR457458}, which includes only the $p$-divisible part of the \'{e}tale quotient.

We will consider three maps $j$, $\F$, and $V$ (which are defined for each $n$ but we suppress that from the notation).  The map $j$  is simply the map
$$
j:\R f_*\mmu _{p^n}\rightarrow \R f_*\mmu _{p^{n+1}}
$$
induced by the inclusion $\mmu _{p^n}\hookrightarrow \mmu _{p^{n+1}}.$
The map
$$
\F :\sigma _*\R f_*\mmu _{p^{n+1}}\rightarrow \R f_*\mmu _{p^n}
$$
is the map induced by associating to a map $\Sp (A)\rightarrow X$ with Frobenius twist $\Sp (A^{(p)})\rightarrow X^{(p)}$ the pullback map
$$
\R\Gamma (\Sp (A^{(p)}), \mmu _{p^{n+1}})\rightarrow \R \Gamma (\Sp (A), \mmu _{p^n})
$$
given by pullback along the relative Frobenius map $\F _{A/k}:\Sp (A)\rightarrow \Sp (A^{(p)})$, and then taking homotopy limits over all such morphisms $\Sp (A)\rightarrow X$.  The map
$$
V:\R f_*\mmu _{p^n}\rightarrow \sigma _*\R f_*\mmu _{p^{n+1}}
$$
is the adjunction map $\R f_*\mmu _{p^n}\rightarrow \sigma _*\R f_*\mmu _{p^n}$ followed by $\sigma _*j$.

It will be useful to represent these maps using the complex $p^n:\mathbf{G}_m\rightarrow \mathbf{G}_m$, which gives a resolution of $\mmu _{p^n}$ by smooth group schemes.  The map $j$ is described by the commutative diagram
$$
\xymatrix{
\R f_*\mathbf{G}_m\ar[r]^-{p^n}\ar[d]^-{\text{id}}& \R f_*\mathbf{G}_m\ar[d]^-p\\
\R f_*\mathbf{G}_m\ar[r]^-{p^{n+1}}& \R f_*\mathbf{G}_m.}
$$
To describe the map $\F ,$ let $\Sp (A)\rightarrow X$ be a morphism and consider the associated diagram
$$
\xymatrix{
\Sp (A)\ar[r]^-{\F _{A/k}}\ar@/^2pc/[rr]^-{\F _A}\ar[rd]& \Sp (A^{(p)})\ar[d]\ar[r]^-\pi & \Sp (A)\ar[d]\\
& \Sp (k)\ar[r]^-\sigma & \Sp (k),}
$$
with $\pi $ an isomorphism.  The map $\F$ is defined by the associated commutative square
$$
\xymatrix{
A^{(p)*}\ar[d]^-{\F _{A/k}^*}\ar[r]^-{p^{n+1}}& A^{(p)*}\ar[d]^-{(\pi ^*)^{-1}}\\
A^*\ar[r]^-{p^n}& A^*}
$$
and taking homotopy limits over morphisms $\Sp (A)\rightarrow X$.  Finally the map $V$ is defined by the commutative square
$$
\xymatrix{
\mathbf{G}_{m}\ar[r]^-{p^n}\ar[d]^-{\text{adj}}& \mathbf{G}_m\ar[d]^-{p\cdot \text{adj}}\\
\F _{X*}\mathbf{G}_m\ar[r]^-{p^{n+1}}& \F _{X*}\mathbf{G}_m,}
$$
where $\text{adj}$ denotes the adjunction map.

\subsection{Higher order companion group schemes}
We will compare the extended Artin-Mazur formal group with the large torsion limit of the flat cohomology of certain variants of the companion group schemes.  

Let $\varpi _n$ denote $\F _{X/k*}^n\mmu _{p^n}$ on the $n$-th Frobenius twist $X^{(p^n)}$, and let $\nu _n$ denote the cokernel of the inclusion $\mmu _{p^n, X^{(p^n)}}\hookrightarrow \varpi _n$ given by adjunction, so we have a short exact sequence
\begin{equation}\label{E:SES}
0\rightarrow \mmu _{p^n, X^{(p^n)}}\rightarrow \varpi _n\rightarrow \nu _n\rightarrow 0.
\end{equation}

For a group scheme $\mls G$ over $k$ (the main examples we will consider are $\mmu _{p^n}$ and $\mathbf{G}_m$) with base change $\mls G_X$ to $X$ let $\alpha _n:\F _{X*}^n\mls G\rightarrow \mls G$ be the map given by associating to $U\rightarrow X$ the map
$$
\F _{U/X}^{n*}:\mls G(U\times _{X, \F _X^n}X)\rightarrow \mls G(U)
$$
induced by the relative $n$-th power Frobenius $\F _{U/X}^n:U\rightarrow U\times _{X, \F _X^n}X$.  Note that $\alpha _1$ is the map $\alpha $ considered in \ref{P:2.8}.

\begin{lem} The map $\alpha _n:\F _{X*}^n\mathbf{G}_{m, X}\rightarrow \mathbf{G}_{m, X}$ is surjective with kernel $\pi _{n*}\varpi _n$.  Since $\pi _n$ is an isomorphism this is equivalent to the statement that the induced map $\F ^n_{X/k*}\mathbf{G}_{m, X^{(p^n)}}\rightarrow \mathbf{G}_{m, X^{(p^n)}}$ is surjective with kernel $\varpi _n$.
\end{lem}
\begin{proof}
Note that the composition 
$$
\xymatrix{
\F _{X*}^n\mathbf{G}_{m, X}\ar[r]^-{\alpha _n}& \mathbf{G}_{m, X}\ar@{^{(}->}[r]& \F _{X*}^n\mathbf{G}_{m, X}}
$$
is the map induced by multiplication by $p^n$ on $\mathbf{G}_{m, X}$.  Since the second map is injective this implies that the kernel of $\alpha _n$ is $\pi _{n*}\varpi _n$.  To see the first assertion we may work locally on $X$ so may assume that $X = \Sp (R)$ is affine.  For an $R$-algebra $A$ the map $\alpha _n$ on $A$ is induced by the map
$$
A\otimes _{R, \F _R^n}R\rightarrow A, \ \ a\otimes f\mapsto a^{p^n}f.
$$
Given $u\in A^*$ we therefore find that $u$ is in the image of $\alpha _n$ after making the flat extension $A\rightarrow A[z]/(z^{p^n}-u)$.
\end{proof}

\begin{pg}\label{P:7.4}
It follows that we can represent $\mmu _{p^n}$, $\pi _{n*}\varpi _n$, and $\pi _{n*}\nu _n$ by the following complexes of smooth group schemes:
\begin{enumerate}
\item $\mmu _{p^n} =\xymatrix{[\mathbf{G}_{m, X}\ar[r]^-{p^n}& \mathbf{G}_{m, X}]}$,
\item $\pi _{n*}\varpi _n = \xymatrix{[\F _{X*}^n\mathbf{G}_{m, X}\ar[r]^-{\alpha _n}& \mathbf{G}_{m, X}]}$,
\item $\pi _{n*}\nu _n[-1] = \xymatrix{[\mathbf{G}_{m, X}\ar[r]& \F _{X*}^n\mathbf{G}_{m, X}]},$
\end{enumerate}
where the last map is the $n$-power Frobenius pullback on $\mathbf{G}_{m, X}$.
\end{pg}
\begin{lem}\label{L:6.5}
   With notation and assumptions as in \ref{cor:DM and TC for Phi, G_m case} we have 
$$
        \DM(\widehat{\R^if^{(p^n)}_*\nu_n})\simeq \rH ^{i+1}(X,\CW\mathscr{O}_X(\F^n)), \ \ 
        \DM(\widehat{\R^if^{(p^n)}_*\varpi_n})\simeq \rH ^i(X,\CW\mathscr{O}_X(V^n)).
$$
 In particular, the action of $\F $ (resp. $V$) on $\DM(\widehat{\R^if_*\nu_n})$ (resp. $\DM(\widehat{\R^if_*\varpi_n})$) is nilpotent implying that $\widehat{\R^if_*\nu_n}$ (resp. $\widehat{\R^if_*\varpi_n}$) is unipotent (resp. local).
\end{lem}
\begin{proof}
    This is a consequence of \ref{thm: DM and CT for Phi^i}.   Note that $\uTC _X(\F _{X*}^n\mathbf{G}_m)\simeq \F _{X*}^n \CW\mc O_X$, which we can identify with $\CW \mc O_X$ since $\F _X^n$ is a homeomorphism.  With this identification, it remains to show that  the functor $\TC_X$ takes the map $\alpha_n$ to $V^n\colon \CW\mathscr{O}_X\to\CW\mathscr{O}_X$, which follows from the relations $F_{X/S}^{n*}\circ\alpha_n=\cdot p^n$ and $FV=p$, and the fact that $F$ is injective on $\CW\mathscr{O}_X$.

\end{proof}

\subsection{Two distinguished triangles}
The natural inclusion of (1) into (2) induces a distinguished triangle
\begin{equation}\label{E:triangle1}
\pi _{n*}\nu _n[-1]\rightarrow \mmu _{p^n}\rightarrow \pi _{n*}\varpi _n\rightarrow \pi _{n*}\nu _n,
\end{equation}
which is just the rotation of the triangle defined by \eqref{E:SES}.  
Applying $\R f_*$ this also gives a distinguished triangle
\begin{equation}\label{E:triangle1b}
\xymatrix{
\sigma ^n_*\R f^{(p^n)}_*\nu _n[-1]\rightarrow \R f_*\mmu _{p^n}\rightarrow \sigma ^n_*\R f^{(p^n)}_*\varpi _n\rightarrow \sigma ^n_*\R f^{(p^n)}_*\nu _n.}
\end{equation}

Since $\mathbf{G}_{m, X}$ is smooth over $X$, and therefore acyclic for $\F _{X*}^n$, we get a presentation of $\R \F^n _{X*}\mmu _{p^n}$ as the complex 
$$
\xymatrix{[\F _{X*}^n\mathbf{G}_{m, X}\ar[r]^-{p^n}& \F _{X*}^n\mathbf{G}_{m, X}].}
$$
The commutative square
$$
\xymatrix{
\F _{X*}^n\mathbf{G}_{m, X}\ar[d]^-{\alpha _n}\ar[r]^-{p^n}& \F _{X*}^n\mathbf{G}_{m, X}\ar@{=}[d]\\
\mathbf{G}_{m, X}\ar[r]& \F _{X*}^n\mathbf{G}_{m, X}}
$$
therefore defines a distinguished triangle
\begin{equation}\label{E:triangle2c}
\pi _{n*}\varpi _n\rightarrow \R \F _{X*}^n\mmu _{p^n}\rightarrow \pi _{n*}\nu _n[-1]\rightarrow \pi _{n*}\varpi _n[1],
\end{equation}
or equivalently (applying $\pi ^{-1}$) a distinguished triangle
$$
\varpi _n\rightarrow \R \F _{X/k*}^n\mmu _{p^n}\rightarrow \nu _n[-1]\rightarrow \varpi _n[1],
$$
which upon applying $\R f^{(p^n)}_*$ gives a distinguished triangle
\begin{equation}\label{E:triangle2b}
\R f^{(p^n)}_*\varpi _n\rightarrow \R f_*\mmu _{p^n}\rightarrow \R f^{(p^n)}_*\nu _n[-1]\rightarrow \R f^{(p^n)}_*\varpi _n[1].
\end{equation}

The complexes $\R f_*^{(p^n)}\varpi _n$ and $\R f_*^{(p^n)}\nu _n$ also have maps $j$, $\F$, and $V$ defined as follows.

\subsection{The maps for $\R f^{(p^n)}_*\varpi _n$}

The commutative diagram
$$
\xymatrix{
\F _{X*}^{n+1}\mathbf{G}_m\ar[d]^-{\text{id}}\ar[r]^-{\F _{X*}\alpha _n}& \F _{X*}\mathbf{G}_m\ar[d]^-{\alpha _1}\\
\F _{X*}^{n+1}\mathbf{G}_m\ar[r]^-{\alpha _{n+1}}&\mathbf{G}_m}
$$
defines a map
\begin{equation}\label{E:jmap}
\sigma _*^{n+1}\R f_*^{(p^n)}\varpi _n\rightarrow \sigma _*^{n+1}\R f_*^{(p^{n+1})}\varpi _{n+1},
\end{equation}
or equivalently a map $j:\R f_*^{(p^n)}\varpi _n\rightarrow \R f_*^{(p^{n+1})}\varpi _{n+1}.$ The commutative diagram
$$
\xymatrix{
\F _{X*}^{n+1}\mathbf{G}_m\ar[d]^-{\alpha _1}\ar[r]^-{\alpha _{n+1}}& \mathbf{G}_m\ar[d]^-{\text{id}}\\
\F _{X*}^n\mathbf{G}_m\ar[r]^-{\alpha _n}& \mathbf{G}_m}
$$
defines a map $\sigma _*^{n+1}\R f^{(p^{n+1})}_*\varpi _{n+1}\rightarrow \sigma _*^{n}\R f^{(p^{n})}_*\varpi _{n}$, or equivalently a map $\F :\sigma _*\R f_*^{(p^{n+1})}\varpi _{n+1}\rightarrow \R f^{(p^n)}_*\varpi _n.$  Finally the commutative diagram
$$
\xymatrix{
\F _{X*}^n\mathbf{G}_m\ar[r]^-{\alpha _n}\ar[d]^-{\text{adj}}& \mathbf{G}_m\ar[d]^-p\\
\F _{X*}^{n+1}\mathbf{G}_m\ar[r]^-{\alpha _{n+1}}& \mathbf{G}_m}
$$
defines a map $\sigma ^n_*\R f^{(p^n)}_*\varpi _n\rightarrow \sigma ^{n+1}_*\R f^{(p^{n+1})}_*\varpi _{n+1}$ or equivalently a map $V:\R f^{(p^n)}_*\varpi _n\rightarrow \sigma _*\R f^{(p^{n+1})}_*\varpi _{n+1}$.

Note that by definition the cone of  \eqref{E:jmap} is isomorphic to $\R f_*\pi _{1*}\varpi _1\simeq \sigma _*\R f^{(p)}_*\varpi _1$ and therefore we obtain a distinguished triangle
\begin{equation}\label{E:7.7.1}
\xymatrix{
\R f_*^{(p^n)}\varpi _n\ar[r]^-j& \R f_*^{(p^{n+1})}\varpi _{n+1}\ar[r]& \sigma ^{n*}\R f^{(p)}_*\varpi _1\ar[r]&\R f_*^{(p^n)}\varpi _n[1],}
\end{equation}
 by applying $\sigma ^{(n+1)*}$ to the distinguished triangle
$$
\sigma _*^{n+1}\R f_*^{(p^n)}\varpi _n\rightarrow \sigma _*^{n+1}\R f_*^{(p^{n+1})}\varpi _{n+1}\rightarrow \R f_*^{(p^{n+1})}\pi _{1*}\varpi _1\rightarrow  \R f_*^{(p^n)}\varpi _n[1].
$$

\begin{cor}\label{C:local} For all $i$ the sheaf $\R ^if_*^{(p^n)}\varpi _n$ is represented by a finite local group scheme.
\end{cor}
\begin{proof}
    This follows by induction on $n$ from \eqref{E:7.7.1} and the base case \ref{T:theoremA} (ii).
\end{proof}

\subsection{The maps for $\R f^{(p^n)}_*\nu _n$}

The commutative diagram
$$
\xymatrix{
\F _{X*}\mathbf{G}_m\ar[d]^-{\alpha _1}\ar[r]^-{\text{adj}}& \F _{X*}^{n+1}\mathbf{G}_m\ar[d]^-p\\
\mathbf{G}_m\ar[r]^-{\text{adj}}& \F _{X*}^{n+1}\mathbf{G}_m}
$$
defines a map $\sigma _*^{n+1}\R f^{(p^n)}_*\nu _n\rightarrow \sigma _*^{n+1}\R f_*^{(p^{n+1})}\nu _{n+1}$ (note that the top row of this diagram is $\F _{X*}$ applied to \ref{P:7.4} (3)), or equivalently a map $j:\R f^{(p^n)}_*\nu _n\rightarrow \R f_*^{(p^{n+1})}\nu _{n+1}$.
The commutative diagram
$$
\xymatrix{
\mathbf{G}_m\ar[d]^-p\ar[r]^-{\text{adj}}& \F _{X*}^{n+1}\mathbf{G}_m\ar[d]^-{\alpha _1}\\
\mathbf{G}_m\ar[r]^-{\text{adj}}& \F _{X*}^n\mathbf{G}_m}
$$
defines a map $\sigma ^{n+1}_*\R f^{(p^{n+1})}_*\nu _{n+1}\rightarrow \sigma _*^{n}\R f_*^{(p^n)}\nu _n$, or equivalently a map $\F :\sigma _*\R f^{(p^{n+1})}_*\nu _{n+1}\rightarrow \R f_*^{(p^n)}\nu _n.$  Finally the commutative diagram
$$
\xymatrix{
\mathbf{G}_m\ar[d]^-{\text{id}}\ar[r]^-{\text{adj}}& \F _{X*}^n\mathbf{G}_m\ar[d]^-{\text{adj}}\\
\mathbf{G}_m\ar[r]^-{\text{adj}}& \F _{X*}^{n+1}\mathbf{G}_m}
$$
defines a map $\sigma ^n_*\R f^{(p^n)}_*\nu _n\rightarrow \sigma _{*}^{n+1}\R f^{(p^{n+1})}_*\nu _{n+1}$, or equivalently a map $V:\R f^{(p^n)}_*\nu _n\rightarrow \sigma _*\R f^{(p^{n+1})}_*\nu _{n+1}$.
Observe that by definition of $V$ we have a distinguished triangle
\begin{equation}\label{E:7.9.1}
\xymatrix{
\sigma ^n_*\R f^{(p^n)}_*\nu _n\ar[r]^-{\sigma ^n_{*}V}& \sigma _{*}^{n+1}\R f^{(p^{n+1})}_*\nu _{n+1}\ar[r]& \R f_*\F _{X*}^n\pi _{1*}\nu _1[-1]\ar[r]& \sigma ^n_*\R f^{(p^n)}_*\nu _n[1].}
\end{equation}

\begin{cor}\label{C:unipotent} For all $i$ the sheaf $\R ^if^{(p^n)}_*\nu _n$ is represented by a unipotent group scheme.
\end{cor}
\begin{proof}
    For $n=1$ this follows from \ref{T:cohisunipotent}.  The result for general $n$ follows from this, induction using \eqref{E:7.9.1}, and the observation that by \ref{L:smoothvanishing} (i) the sheaf $\pi _{1*}\nu _1$ is acyclic for $\F _{X*}$ so $\R ^if_*\F _{X*}^n\pi _{1*}\simeq \sigma ^{n+1}_*\R ^if^{(p)}_*\nu _1$.
\end{proof}

\begin{lem}\label{L:7.7} (i) The sequences \eqref{E:triangle1b} are compatible with $V$ in the sense that the induced diagrams 
$$
\xymatrix{
\sigma ^n_*\R f_*^{(p^n)}\nu _n[-1]\ar[r]\ar[d]^-V& \R f_*\mmu _{p^n}\ar[d]^-j\ar[r]& \sigma ^n_*\R f^{(p^n)}_*\varpi _n\ar[d]^-V\ar[r]& \sigma ^n_*\R f_*^{(p^n)}\nu _n\ar[d]^-V\\
\sigma ^{n+1}_*\R f_*^{(p^{n+1})}\nu _{n+1}[-1]\ar[r]&\R f_*\mmu _{p^{n+1}}\ar[r]& \sigma ^{n+1}_*\R f_*^{(p^{n+1})}\varpi _{n+1}\ar[r]& \sigma ^{n+1}_*\R f_*^{(p^{n+1})}\nu _{n+1}}
$$
commute.

(ii) The sequences \eqref{E:triangle2b} are compatible with the maps $j$ in the sense that the diagrams
$$
\xymatrix{
\R f_*^{(p^n)}\varpi _n\ar[r]\ar[d]^-j& \R f_*\mmu _{p^n}\ar[d]^-j\ar[r]& \R f^{(p^n)}_*\nu _n[-1]\ar[d]^-j\ar[r]& \R f_*^{(p^n)}\varpi _n\ar[d]^-j\\
\R f_*^{(p^{n+1})}\varpi _{n+1}\ar[r]&\R f_*\mmu _{p^{n+1}}\ar[r]& \R f_*^{(p^{n+1})}\nu _{n+1}\ar[r]& \R f_*^{(p^{n+1})}\varpi _{n+1}}
$$
commute.
\end{lem}
\begin{proof}
Statement (i) follows from consideration of the commutative diagram
$$
\xymatrix{
\mathbf{G}_m\ar[r]^-{p^n}\ar@{=}[d]\ar@/^2pc/[rr]^-{\text{adj}}& \mathbf{G}_m\ar[d]^-p\ar@/^2pc/[rr]^-{\text{id}}& \F _{X*}^n\mathbf{G}_m\ar[r]^-{\alpha _n}\ar[d]^-{\text{adj}}& \mathbf{G}_m\ar[d]^-p\\
\mathbf{G}_m\ar[r]^-{p^{n+1}}\ar@/_2pc/[rr]_{\text{adj}}& \mathbf{G}_m\ar@/_2pc/[rr]_-{\text{id}}& \F _{X*}^{n+1}\mathbf{G}_m\ar[r]^-{\alpha _{n+1}}& \mathbf{G}_m.}
$$
The second statement follows from consideration of the commutative diagram
$$
\xymatrix{
\F _{X*}^{n+1}\mathbf{G}_m\ar@{=}[d]\ar[r]^-{p^n}\ar@/^2pc/[rr]^-{\F _{X*}\alpha _n}& \F _{X*}^{n+1}\mathbf{G}_m\ar[d]^-p\ar@/^2pc/[rr]^-{\text{id}}& \F _{X*}\mathbf{G}_m\ar[d]^-{\alpha _1}\ar[r]^-{\text{adj}}& \F _{X*}^{n+1}\mathbf{G}_m\ar[d]^-p\\
\F _{X*}^{n+1}\mathbf{G}_m\ar[r]^-{p^{n+1}}\ar@/_2pc/[rr]_-{\alpha _{n+1}}& \F _{X*}^{n+1}\mathbf{G}_m\ar@/_2pc/[rr]_-{\text{id}}& \mathbf{G}_m\ar[r]^-{\text{adj}}& \F _{X*}^{n+1}\mathbf{G}_m.}
$$
\end{proof}

\begin{cor}
    There are distinguished triangles
    \begin{equation}\label{eq:triangle at infinity1}
         \text{\rm colim}_V \ \sigma ^n_*\R f^{(p^n)}_*\nu_{n}[-1]\to \R f_*\mmu_{p^{\infty }}\to\text{\rm colim}_V \ \sigma ^n_*\R f^{(p^n)}_*\varpi_n\xrightarrow{+1}
    \end{equation}
    \begin{equation}\label{eq:triangle at infinity2}
       \text{\rm colim}_j \ \R f^{(p^n)}_*\varpi_{n}\to \R f_*\mmu_{p^{\infty }}\to \text{\rm colim}_j \ \R f^{(p^n)}_*\nu_n[-1]\xrightarrow{+1}
    \end{equation}
\end{cor}
\begin{proof}
  This follows  from \ref{L:7.7} by taking colimits.
\end{proof}

\begin{prop}  Let $i\geq 0$ be an integer.
Taking cohomology in degree $i$ of~\eqref{eq:triangle at infinity1} we obtain an exact sequence
\[
    0\to \text{\rm colim}_V \ \sigma ^n_*\R^{i-1}f^{(p^n)}_*\nu_{n}\to \R^if^{(p^n)}_*\mmu_{p^{\infty}}\to \text{\rm colim}_V \ \sigma ^n_*\R^if^{(p^n)}_*\varpi_n\to 0
\]
which is the unipotent--multiplicative decomposition (\cite[Theorem on p. 39]{Demazure})
\[
    0\to \Psi^i_{\mathrm{uni}}\to\Psi^i\to\Psi^i_{\mathrm{mult}}\to 0
\]
of $\Psi^i$. Taking cohomology in degree $i$ of~\eqref{eq:triangle at infinity2} gives an exact sequence
\[
    0\to \text{\rm colim}_j \ \R^if^{(p^n)}_*\varpi_{n}\to \R^if_*\mmu_{p^{\infty}}\to \text{\rm colim}_j \ \R^{i-1}f^{(p^n)}_*\nu_n\to 0
\]
which is the connected-\'{e}tale decomposition (\cite[Proposition on p. 34]{Demazure})
\[
    0\to \Phi^i_{\fl}\to\Psi^i\to (\Psi^i)_{\et}\to 0
\]
of $\Psi^i$.
\end{prop}
\begin{proof}
    The formal group $\varinjlim_V\R^if^{(p^n)}_*\varpi_n$ is connected, because each of the group schemes $\R^if^{(p^n)}_*\varpi_n$ is finite and local \ref{C:local}. Its Dieudonn\'{e} modules is the $i$-th cohomology of the direct limit $\varinjlim_F\CW\mathscr{O}_X=\CW\mathscr{O}_X[F^{-1}]$. As $F$ is injective on $\CW\mathscr{O}_X$, it induces an isomorphism in the limit. It follows that $\varinjlim_V\R^if^{(p^n)}_*\varpi_n$ is multiplicative \cite[3.14]{MR241435}. Moreover, the formal group $\text{\rm colim}_V \ \sigma ^n_*\R^{i-1}f^{(p^n)}_*\nu_{n}$ is unipotent by \ref{C:unipotent}, being the formal group associated to a unipotent algebraic group. Since there are no nonzero maps from a multiplicative group to a unipotent group  the first claim follows.
    
    The formal group $\text{\rm colim}_j \ \R^if^{(p^n)}_*\varpi_{n}$ is connected, again by \ref{C:local}. Consider the map to $\Psi^i$. On the Dieudonn\'{e} modules of the completions, this map is induced by the map $\varinjlim_{(\mathrm{id},V)}\CW\mathscr{O}_X(V^n)\to\CW\mathscr{O}_X$, which is an isomorphism ($V$ is surjective on $\CW\mathscr{O}_X$). It follows that this map identifies $\text{\rm colim}_j\R^if^{(p^n)}_*\varpi_{n}$ with the connected component of $\Psi^i$. Since there are no nonzero maps from an \'etale group scheme to a connected group scheme the second assertion follows.
\end{proof}

\subsection{The flat cohomology of $\mmu_p$, $\nu_X$, and $\varpi_X$}

Let $X$ be a smooth proper variety over the perfect field $k$.  
Following Illusie \cite[II.6A]{Ill79}, we now explain how to relate the Dieudonn\'e modules of $\R^if_*\mmu_p$, $\R^if_*\nu_X$, and $\R^if_*\varpi_X$ to de Rham cohomology. 

\begin{pg}
The description will be in terms of the sheaves $B_n\Omega ^1_X$  and their union $B_\infty \Omega ^1_X:= \cup _{n}B_n\Omega ^1_X$ discussed in \ref{P:1.9intro}.

Consider the natural map $d:\mls O_X\rightarrow B_\infty \Omega ^1_X$ and view this as a complex with $\mls O_X$ placed in degree $0$, so we have a distinguished triangle
\begin{equation}\label{eq:a not distinguished triangle}
    B_{\infty}\Omega^1_X[-1]\xrightarrow{\iota} [\mathscr{O}_X\xrightarrow{d}B_{\infty}\Omega^1_X]\xrightarrow{\pi}\mathscr{O}_X\xrightarrow{+1}
\end{equation}
We also have a diagram
\[
    \begin{tikzcd}
        0\arrow{r}&\mathscr{O}_X\arrow{r}{F}\arrow{d}&\mathscr{O}_X\arrow{d}{d}\arrow{r}&\mathscr{O}_X/\mathscr{O}_X^p\arrow[hook]{d}{d}\arrow{r}&0\\
        &0\arrow{r}&B_{\infty}\Omega^1_X\arrow[equals]{r}&B_{\infty}\Omega^1_X\arrow{r}&0
    \end{tikzcd}
\]
with exact rows. Combining this with the quasi-isomorphisms
\[
    [\mathscr{O}_X/\mathscr{O}_X^p\xrightarrow{d}B_{\infty}\Omega^1_X]\simeq B_{\infty}\Omega^1_X/B_1\Omega^1_X[-1]\xrightarrow{C}B_{\infty}\Omega^1_X[-1]
\]
we find a second distinguished triangle
\begin{equation}\label{eq:a not distinguished triangle 2}
    \mathscr{O}_X\xrightarrow{F}[\mathscr{O}_X\xrightarrow{d}B_{\infty}\Omega^1_X]\xrightarrow{C}B_{\infty}\Omega^1_X[-1]\xrightarrow{+1}
\end{equation}

Let $\F ^\bullet $  be the endomorphism of the complex $\mls O_X\rightarrow B_\infty \Omega ^1_X$ given by the composition 
$$
\xymatrix{
[\mls O_X\rightarrow B_\infty \Omega ^1_X]\ar[r]^-\pi & \mls O_X\ar[r]^-{\F _X}& [\mls O_X\rightarrow B_\infty \Omega ^1_X],
}
$$
and let $C^\bullet $ be the endomorphism given by the composition
$$
\xymatrix{
[\mls O_X\rightarrow B_\infty \Omega ^1_X]\ar[r]^-C& B_\infty \Omega ^1_X[-1]\ar[r]^-{\iota }& [\mls O_X\rightarrow B_\infty \Omega ^1_X].}
$$
\end{pg}

\begin{thm}\label{thm:dieudonne module computation, de rham version}
    Setting $\nu _X := \pi _*\nu _1$ and $\varpi _X:= \pi _*\varpi _1$, there are canonical isomorphisms
    \begin{align*}
        (\DM(\widehat{\R^if_*\mmu_p}), \F,V)&\simeq (\rH ^i(X,[\mathscr{O}_X\xrightarrow{d}B_{\infty}\Omega^1_X]), \F^{\bullet},C^{\bullet})\\
        (\DM(\widehat{\R^if_*\nu_{X}}),\F,V)&\simeq (\rH ^i(X,B_{\infty}\Omega^1_X),0,C)\\
        (\DM(\widehat{\R^if_*\varpi_X}),\F,V)&\simeq (\rH ^i(X,\mathscr{O}_X),\F,0).
    \end{align*}
    
    Furthermore, under these isomorphisms the long exact sequence
    \begin{equation}\label{eq:twisted LES}
        \ldots\to \rH ^{i-1}(X,B_{\infty}\Omega^1_X)\xrightarrow{\iota} \rH ^i(X,[\mathscr{O}_X\xrightarrow{d}B_{\infty}\Omega^1_X])\xrightarrow{\pi} \rH ^i(X,\mathscr{O}_X)\xrightarrow{d}  \rH ^{i}(X,B_{\infty}\Omega^1_X)\to\ldots
    \end{equation}
    induced by the distinguished triangle~\eqref{eq:a not distinguished triangle} agrees with the one defined by ~\eqref{E:triangle1b}, and the long exact sequence
    \begin{equation}\label{eq:twisted LES 2}
        \ldots\to \rH ^{i}(X,\mathscr{O}_X)\xrightarrow{\F} \rH ^i(X,[\mathscr{O}_X\xrightarrow{d}B_{\infty}\Omega^1_X])\xrightarrow{C} \rH ^{i-1}(X,B_{\infty}\Omega^1_X)\to \rH ^{i+1}(X,\mathscr{O}_X)\to\ldots
    \end{equation}
    induced by~\eqref{eq:a not distinguished triangle 2} agrees with the one given by ~\eqref{E:triangle2b}.
\end{thm}

\begin{rem}
    The sequences~\eqref{eq:twisted LES} and~\eqref{eq:twisted LES 2} are sequences of Dieudonn\'{e} modules. It follows that the image of the boundary map
    \[
        \rH ^{i-1}(X,B_{\infty}\Omega^1_X)\to \rH ^{i+1}(X,\mathscr{O}_X)
    \]
    is contained in $\rH ^{i+1}(X,\mathscr{O}_X)[\F]\subset \rH ^{i+1}(X,\mathscr{O}_X)$. In particular, if $\F$ acts invertibly on $\rH ^i(X,\mathscr{O}_X)$ for all $i$, then all the boundary maps vanish. Similarly, the image of the boundary map
    \[
        \rH ^{i}(X,\mathscr{O}_X)\xrightarrow{\partial} \rH ^{i}(X,B_{\infty}\Omega^1_X)
    \]
    is contained in $\rH ^{i}(X,B_{\infty}\Omega^1_X)[C]=\image(\rH ^i(X,B_1\Omega^1_X))\subset \rH ^{i}(X,B_{\infty}\Omega^1_X)$.
    
    The submodules $\rH ^{i+1}(X,\mathscr{O}_X)[\F]$ and $\rH ^{i}(X,B_{\infty}\Omega^1_X)[C]$ have both $\F$ and $V$ zero. Such a Dieudonn\'{e} module corresponds to a direct sum of copies of $\aalpha_p$.
\end{rem}

\begin{proof}[Proof of \ref{thm:dieudonne module computation, de rham version}]
 To ease notation we abbreviate $\W := \W \mls O_X$, $\BW := \BW\mls O_X$, $\CW := \CW \mls O_X$, $B:= B_\infty \Omega ^1_X$, and $\mls D:= [\mls O_X\xrightarrow{d}B]$.
Throughout, we follow the notational conventions of  \ref{cor:DM and TC for Phi, G_m case}, and for a map of complexes $g\colon E\rightarrow E'$ we use the convention $\text{\rm Cone}(g)^n = E^{n+1}\oplus E^{\prime n}$, $d(x, y) = (-dx, g(x)+dy)$. 

Consider the presentations by complexes of smooth group schemes from 7.4 and \eqref{E:triangle2c} (with $n=1$)
$$
\begin{aligned}
M_{\mmu }:= [\mathbf{G}_m\xrightarrow{p}\mathbf{G}_m], \ \ M_{\varpi }:= [\F _{X*}\mathbf{G}_m\xrightarrow{\alpha }\mathbf{G}_m], \\
M_\nu := [\mathbf{G}_m\xrightarrow{\text{\rm adj}}\F _{X*}\mathbf{G}_m], \ \ M_{\F }:= [\F _{X*}\mathbf{G}_m\xrightarrow{p}\F _{X*}\mathbf{G}_m]
\end{aligned}
$$
of $\mmu _p$, $\pi _*\varpi _1$, $\pi _*\nu _1[-1]$, and $\R \F _{X*}\mmu _p$ respectively, and the maps of complexes
$$
u:= (\text{\rm id}, \alpha )\colon M_\nu \rightarrow M_{\mmu }, \ \ \ u':= (\text{\rm id}, \text{\rm adj})\colon M_\varpi \rightarrow M_{\F },
$$
which are maps of complexes because $\alpha \circ \text{\rm adj} = p$ and $\text{\rm adj}\circ \alpha = p$ (see the proof of 7.3).  The map $\text{\rm Cone}(u)\rightarrow M_\varpi $ given by $(x, y)\mapsto x+\text{\rm adj}(y)$ in degree $0$ and the identity in degree $1$, and the map $\text{\rm Cone}(u')\rightarrow M_\nu $ given by $(x, y)\mapsto x+\alpha (y)$ in degree $0$ and the identity in degree $1$, are termwise surjective with acyclic kernels, hence quasi-isomorphisms, and their restrictions to $M_{\mmu }$ and $M_{\F }$ are $(\text{\rm adj}, \text{\rm id})$ and $(\alpha , \text{\rm id})$.  We take \eqref{E:triangle1} and the triangle $\pi _*\varpi _1\rightarrow \R \F _{X*}\mmu _p\rightarrow \pi _*\nu _1[-1]$ preceding \eqref{E:triangle2b} to be, by definition, the mapping-cone triangles of $u$ and $u'$.  

 The isomorphisms of \ref{thm: DM and CT for Phi^i} are functorial for maps of bounded complexes of smooth group schemes and compatible with shifts, as is clear from their construction, and since $\DM _X$ is applied termwise it commutes with mapping cones.  Since $F\mapsto \widehat F$ and $\DM $ are exact \ref{lem:completions and sheafification}, it follows that for any map $g\colon \mathbf{G}\rightarrow \mathbf{H}$ of such complexes, the isomorphisms of \ref{thm: DM and CT for Phi^i} (applied as in \ref{cor:DM and TC for Phi, G_m case}) identify the long exact sequence of the groups $\DM (\widehat{\R ^if_*(-)})$ attached to the cone triangle of $g$ with the long exact sequence of the groups $\rH ^i(X, -)$ attached to the cone triangle of $\DM _X(g)$.  By \ref{cor:DM and TC for Phi, G_m case} and \ref{L:6.5} we have $\DM _X(M_{\mmu }) = \DM _X(M_{\F }) = \CW (p)$, $\DM _X(M_\varpi ) = \CW (V)$ and $\DM _X(M_\nu ) = \CW (\F )$, with $\DM _X(\text{\rm adj}) = \F $ and $\DM _X(\alpha ) = V$.  In particular we obtain isomorphisms
\begin{equation}\label{E:DMiso1}
\DM (\widehat{\R ^if_*\nu _X})\simeq \rH ^{i+1}(X, \CW (\F )), \ \ \ \DM (\widehat{\R ^if_*\mmu _p})\simeq \rH ^i(X, \CW (p)),
\end{equation}
\begin{equation}\label{E:DMiso2}
\DM (\widehat{\R ^if_*\varpi _X})\simeq \rH ^i(X, \CW (V)),
\end{equation}
and via these isomorphisms the long exact sequences defined by \eqref{E:triangle1b} and \eqref{E:triangle2b} are identified with the long exact sequences of the cone triangles of $(\text{\rm id}, V)\colon \CW (\F )\rightarrow \CW (p)$ and $(\text{\rm id}, \F )\colon \CW (V)\rightarrow \CW (p)$, namely
\begin{equation}\label{E:TA}
\CW (\F )\xrightarrow{(\text{\rm id}, V)}\CW (p)\xrightarrow{(\F , \text{\rm id})}\CW (V)\xrightarrow{+1}, 
\end{equation}
\begin{equation}\label{E:TB}
\CW (V)\xrightarrow{(\text{\rm id}, \F )}\CW (p)\xrightarrow{(V, \text{\rm id})}\CW (\F )\xrightarrow{+1},
\end{equation}
where $\CW (V)\simeq \text{\rm Cone}(\text{\rm id}, V)$ via $(x, y)\mapsto x+\F y$ and $\CW (\F )\simeq \text{\rm Cone}(\text{\rm id}, \F )$ via $(x, y)\mapsto x+Vy$ in degree $0$.  Finally, the operators $\F $ and $V$ on $\DM (\widehat{\R ^if_*\mmu _p}) = \rH ^i(X, \CW (p))$ are induced by the termwise endomorphisms $(\F , \F )$ and $(V, V)$ of $\CW (p)$, and
\begin{equation}\label{E:FVfactor}
(\F , \F ) = (\text{\rm id}, \F )\circ (\F , \text{\rm id}), \ \ \ (V, V) = (\text{\rm id}, V)\circ (V, \text{\rm id}).
\end{equation}

 Let $\eta \colon \mls O_X = \W _1\mls O_X\rightarrow \CW $ be the inclusion of the first stage of the colimit, and $R\colon \W \rightarrow \mls O_X$ the restriction.  We then have:
\begin{enumerate}
    \item [(a)] $\F $ is injective on $\CW $, and $V$ is surjective on $\CW $ with kernel $\eta (\mls O_X)$.  Moreover $\F \circ \eta = \eta \circ \F _X$ and $V\circ \eta = 0$.
    \item [(b)] The maps $\F ^nd\colon \W _{n+1}\mls O_X\rightarrow \Omega ^1_X$ induce a map $\delta \colon \CW \rightarrow \Omega ^1_X$ which is surjective onto $B$ with kernel $\F (\CW )$ \cite[I.3.11.4]{Ill79}; we have $\delta \circ \eta = d$, and $C\circ \delta = \delta \circ V$ \cite[I.3.11.6]{Ill79}, where $C\colon B\rightarrow B$ is the Cartier operator, whose kernel is $B_1\Omega ^1_X$.
    \item [(c)] Let $\tau \colon \BW \rightarrow \CW $ be the map in \eqref{eq:W, BW, CW SES} and set $\tau _1:= \tau \circ V^{-1}$ ($V$ is bijective on $\BW $).  Then $\tau _1\circ \varepsilon = \eta \circ R$ and $V\circ \tau _1 = \tau $, and the map of complexes
    $$
    (R, \tau _1)\colon [\W /p\xrightarrow{\varepsilon }\BW /p]\rightarrow [\mls O_X\xrightarrow{\eta }\CW /\F ]
    $$
    is a quasi-isomorphism \cite[II, 6.9.8]{Ill79}.
\end{enumerate}

 Define
\begin{enumerate}
    \item [(i)] $Q_V\colon \mls O_X[0]\rightarrow \CW (V)$, given by $\eta $ in degree $0$.  This is a quasi-isomorphism by (a).
    \item [(ii)] $Q_\F \colon \CW (\F )\rightarrow B[-1]$, given by $\delta $ in degree $1$.  This is a map of complexes since $\delta \circ \F = 0$, and a quasi-isomorphism by (a) and (b).
    \item [(iii)] Let $\mls Z:= \text{\rm Cone}(\varepsilon \colon \W (p)\rightarrow \BW (p))$, so
    $$
    \mls Z^{-1} = \W , \ \ \mls Z^0 = \W \oplus \BW , \ \ \mls Z^1 = \BW ,
    $$
    $$
    d(w) = (-pw, \varepsilon w), \ \ d(w', b) = \varepsilon w'+pb.
    $$
    Let $a\colon \mls Z\rightarrow \CW (p)$ be given by $(w', b)\mapsto \tau (b)$ in degree $0$ and $b\mapsto \tau (b)$ in degree $1$, and let $\zeta \colon \mls Z\rightarrow \mls D$ be given by $(w', b)\mapsto R(w')$ in degree $0$ and $b\mapsto \delta \tau _1(b)$ in degree $1$.  The map $a$ is the canonical quasi-isomorphism from the cone of the termwise injective map $\varepsilon $ to its cokernel.  The map $\zeta $ is a map of complexes, since $\tau _1(pb) = \F V\tau _1(b) = \F \tau (b)$ is killed by $\delta $, and $\delta \tau _1(\varepsilon w') = \delta \eta R(w') = dR(w')$.  It is the composite of the quasi-isomorphism $\mls Z\rightarrow [\W /p\xrightarrow{\varepsilon }\BW /p]$ induced by the quasi-isomorphisms $\W (p)\rightarrow (\W /p)[-1]$ and $\BW (p)\rightarrow (\BW /p)[-1]$ (recall that $\W $ and $\BW $ are $p$-torsion free), the quasi-isomorphism in (c), and the isomorphism $[\mls O_X\xrightarrow{\eta }\CW /\F ]\simeq \mls D$ given by $\delta $ in degree $1$ (see (b)); hence $\zeta $ is a quasi-isomorphism.  Set $Q_p:= \zeta \circ a^{-1}\colon \CW (p)\rightarrow \mls D$ in the derived category.
\end{enumerate}

 The triangle \eqref{eq:a not distinguished triangle} is the triangle of the short exact sequence of complexes $0\rightarrow B[-1]\xrightarrow{\iota }\mls D\xrightarrow{\pi }\mls O_X[0]\rightarrow 0$.  Let $\mls K:= \text{Ker}(\pi \circ \zeta \colon \mls Z\rightarrow \mls O_X[0])$, so $\mls K^{-1} = \W $, $\mls K^0 = \{(w', b)\ :\ R(w') = 0\}$, and $\mls K^1 = \BW $.  Since $\pi \circ \zeta $ is termwise surjective and $\zeta (\mls K)\subset \text{Ker}(\pi )$, the map $\zeta $ is a map of short exact sequences
$$
(\mls K\hookrightarrow \mls Z\twoheadrightarrow \mls O_X[0])\rightarrow (B[-1]\hookrightarrow \mls D\twoheadrightarrow \mls O_X[0])
$$
inducing the identity on $\mls O_X[0]$, and hence an isomorphism of the associated triangles.  Define $\kappa \colon \mls K\rightarrow \CW (\F )$ by $\kappa ^0(w', b) = \tau (b)$ and $\kappa ^1(b) = \tau _1(b)$.  This is a map of complexes: for $(w', b)\in \mls K^0$ we have $\kappa ^1(\varepsilon w'+pb) = \eta R(w')+\F \tau (b) = \F \kappa ^0(w', b)$, and $\kappa ^0(-pw, \varepsilon w) = 0$.  By (c),
$$
(\text{\rm id}, V)\circ \kappa = a|_{\mls K}, \ \ \ Q_\F \circ \kappa = \zeta |_{\mls K}
$$
as maps of complexes, and since $\zeta |_{\mls K}$ and $Q_\F $ are quasi-isomorphisms so is $\kappa $.  Thus $(\kappa , a)$ is a map from the pair $(\mls K\hookrightarrow \mls Z)$ to the pair $(\CW (\F )\xrightarrow{(\text{\rm id}, V)}\CW (p))$ by quasi-isomorphisms, and so induces an isomorphism of cone triangles.  Combining, we obtain an isomorphism of triangles from \eqref{E:TA} to \eqref{eq:a not distinguished triangle} whose components on the first two vertices are $Q_\F $ and $Q_p$.  Its component $\phi \colon \CW (V)\rightarrow \mls O_X[0]$ on the third vertex is a map between complexes with cohomology only in degree $0$, and is therefore determined by its effect on $\mathscr H^0$, which we compute.  Given a local section $c$ of $\mls O_X$, choose $w'\in \W $ with $R(w') = c$.  Then $(-\varepsilon w', (w', 0))$ is a $0$-cocycle of $\text{\rm Cone}(\mls K\hookrightarrow \mls Z)$ mapping to $c$ in $\mls Z/\mls K = \mls O_X$.  Its image in $\text{\rm Cone}(\CW (\F )\rightarrow \CW (p))$ is $(\kappa ^1(-\varepsilon w'), a^0(w', 0)) = (-\eta (c), 0)$, which maps to $-\eta (c)$ in $\CW (V)$.  Hence $\phi = -Q_V^{-1}$, and we have an isomorphism of triangles
\begin{equation}\label{E:isoA}
(Q_\F , Q_p, -Q_V^{-1})\colon \eqref{E:TA}\xrightarrow{\ \sim \ }\eqref{eq:a not distinguished triangle}.
\end{equation}

 By (a) there is a short exact sequence of complexes $0\rightarrow \mls O_X[0]\xrightarrow{\eta }\CW (p)\xrightarrow{(V, \text{\rm id})}\CW (\F )\rightarrow 0$.  Since $(\text{\rm id}, \F )\circ Q_V$ is this inclusion, the map of pairs $(Q_V, \text{\rm id})$ identifies its triangle with \eqref{E:TB}, with components $(Q_V, \text{\rm id}, \text{\rm id})$; indeed the induced map $\text{\rm Cone}(\mls O_X\hookrightarrow \CW (p))\rightarrow \text{\rm Cone}(\text{\rm id}, \F )\simeq \CW (\F )$ is $(0, y)\mapsto Vy$ in degree $0$ and the identity in degree $1$, which is the canonical quasi-isomorphism to the quotient.

Let $\mls Z_{\mls O}:= \text{Ker}((V, \text{\rm id})\circ a\colon \mls Z\rightarrow \CW (\F ))$, so $\mls Z_{\mls O}^{-1} = \W $, $\mls Z_{\mls O}^0 = \{(w', b)\ :\ \tau (b)\in \eta (\mls O_X)\}$, and $\mls Z_{\mls O}^1 = \varepsilon (\W )$.  Then $a$ defines a map of short exact sequences
$$
(\mls Z_{\mls O}\hookrightarrow \mls Z\twoheadrightarrow \CW (\F ))\rightarrow (\mls O_X[0]\hookrightarrow \CW (p)\twoheadrightarrow \CW (\F ))
$$
which is the identity on $\CW (\F )$.

On the de Rham side let $\mls D':= [\mls O_X\xrightarrow{d}B_1\Omega ^1_X]\subset \mls D$.  The inclusion $\F (\mls O_X)[0]\subset \mls D'$ is a quasi-isomorphism, and by construction \eqref{eq:a not distinguished triangle 2} is isomorphic to the triangle of $0\rightarrow \mls D'\rightarrow \mls D\rightarrow (B/B_1\Omega ^1_X)[-1]\rightarrow 0$, with the first vertex identified with $\mls O_X$ via $\F $ and the third vertex mapped to $B[-1]$ by $C$.  Since $\zeta ^1(\varepsilon w) = \delta \eta R(w) = dR(w)\in B_1\Omega ^1_X$, we have $\zeta (\mls Z_{\mls O})\subset \mls D'$, so $\zeta $ is a map of short exact sequences
$$
(\mls Z_{\mls O}\hookrightarrow \mls Z\twoheadrightarrow \CW (\F ))\rightarrow (\mls D'\hookrightarrow \mls D\twoheadrightarrow (B/B_1\Omega ^1_X)[-1]).
$$
On the third vertex this map sends $b\in \BW $, whose image in $\CW (\F )^1$ is $\tau (b)$, to the class of $\delta \tau _1(b)$, and $C(\delta \tau _1(b)) = \delta (V\tau _1(b)) = \delta (\tau (b))$ by (b) and (c); so after composing with $C$ it is $Q_\F $.  On the first vertex, both $\mls Z_{\mls O}$ and $\mls D'$ have cohomology only in degree $0$.  Let $(w', b)$ be a $0$-cocycle of $\mls Z_{\mls O}$ with $\tau (b) = \eta (c)$.  Since $\tau (V^{-1}x) = \eta R(x)$ and $\text{Ker}(\tau ) = \varepsilon (\W )$, we can write $b = V^{-1}x+\varepsilon y$ with $x, y\in \W $ and $R(x) = c$.  Using $pV^{-1} = \F $ on $\BW $, the cocycle condition $\varepsilon w'+pb = 0$ gives $w' = -\F x-py$, so $\zeta ^0(w', b) = R(w') = -c^p$.  Thus, with $\mls Z_{\mls O}$ identified with $\mls O_X$ via $a$ and $\mathscr H^0(\mls D')$ identified with $\mls O_X$ via $\F $, the first component is $-\text{\rm id}$.  Altogether we have an isomorphism of triangles
\begin{equation}\label{E:isoB}
(-Q_V^{-1}, Q_p, Q_\F )\colon \eqref{E:TB}\xrightarrow{\ \sim \ }\eqref{eq:a not distinguished triangle 2}.
\end{equation}

 Define the isomorphisms of the theorem as the composites of the isomorphisms \eqref{E:DMiso1} and \eqref{E:DMiso2} with
$$
\rH ^{i+1}(X, \CW (\F ))\xrightarrow{Q_\F }\rH ^i(X, B), \ \ \ \rH ^i(X, \CW (p))\xrightarrow{Q_p}\rH ^i(X, \mls D),
$$
$$
\rH ^i(X, \CW (V))\xrightarrow{-Q_V^{-1}}\rH ^i(X, \mls O_X).
$$
Since \eqref{E:DMiso1} and \eqref{E:DMiso2} identify the long exact sequences defined by \eqref{E:triangle1b} and \eqref{E:triangle2b} with those of \eqref{E:TA} and \eqref{E:TB}, the isomorphisms of triangles \eqref{E:isoA} and \eqref{E:isoB} show that these identify the long exact sequences defined by \eqref{E:triangle1b} and \eqref{E:triangle2b} with \eqref{eq:twisted LES} and \eqref{eq:twisted LES 2}.  It remains to identify the operators.  On $\CW (\F )$, the endomorphism $\F $ becomes $0$ since $\delta \circ \F = 0$, and $V$ becomes $C$ since $C\circ \delta = \delta \circ V$.  On $\CW (V)$, $\F $ becomes the Frobenius since $\F \circ \eta = \eta \circ \F _X$, and $V$ becomes $0$; the sign in $-Q_V^{-1}$ commutes with both.  On $\CW (p)$, write $\gamma \colon \mls D\rightarrow B[-1]$ for the third map of \eqref{eq:a not distinguished triangle 2}.  The isomorphism \eqref{E:isoA} gives the commutative squares
\begin{equation}\label{E:squaresA}
Q_p\circ (\text{\rm id}, V) = \iota \circ Q_\F , \ \ \ -Q_V^{-1}\circ (\F , \text{\rm id}) = \pi \circ Q_p,
\end{equation}
and the isomorphism \eqref{E:isoB} gives the commutative squares
\begin{equation}\label{E:squaresB}
Q_p\circ (\text{\rm id}, \F ) = \F \circ (-Q_V^{-1}), \ \ \ Q_\F \circ (V, \text{\rm id}) = \gamma \circ Q_p.
\end{equation}
Combining \eqref{E:FVfactor}, \eqref{E:squaresA}, and \eqref{E:squaresB} we get
$$
Q_p\circ (\F , \F ) = \F \circ (-Q_V^{-1})\circ (\F , \text{\rm id}) = \F \circ \pi \circ Q_p = \F ^\bullet \circ Q_p,
$$
$$
Q_p\circ (V, V) = \iota \circ Q_\F \circ (V, \text{\rm id}) = \iota \circ \gamma \circ Q_p = C^\bullet \circ Q_p.
$$
This proves the theorem.
\end{proof}

\bibliographystyle{amsplain}
\bibliography{bibliography}{}

@unpublished{BraggOlssonI,
  author = {Bragg, D. and Olsson, M.},
  title  = {Representability of cohomology of finite flat abelian group schemes},
  year   = {2025},
  note   = {\href{https://arxiv.org/abs/2107.11492}{arXiv:2107.11492 [math.AG]}}
}

@misc{stacks-project,
    shorthand    = {Stacks},
    author       = {The {Stacks Project Authors}},
    title        = {\textit{Stacks Project}},
    howpublished = {\url{https://stacks.math.columbia.edu}},
    year         = {2018},
  }

@book {Demazure,
    AUTHOR = {Demazure, M.},
     TITLE = {Lectures on {$p$}-divisible groups},
    SERIES = {Lecture Notes in Mathematics},
    VOLUME = {302},
      NOTE = {Reprint of the 1972 original},
 PUBLISHER = {Springer-Verlag, Berlin},
      YEAR = {1986},
     PAGES = {vi+98},
      ISBN = {3-540-06092-8},
   MRCLASS = {14L05 (11G10)},
  MRNUMBER = {883960},
}

@book {SGA31,
     TITLE = {Sch\'{e}mas en groupes ({SGA} 3). {T}ome {I}. {P}ropri\'{e}t\'{e}s
              g\'{e}n\'{e}rales des sch\'{e}mas en groupes},
    SERIES = {Documents Math\'{e}matiques (Paris) [Mathematical Documents
              (Paris)]},
    VOLUME = {7},
    EDITOR = {Gille, P. and Polo, P.},
      NOTE = {S\'{e}minaire de G\'{e}om\'{e}trie Alg\'{e}brique du Bois Marie 1962--64.
              [Algebraic Geometry Seminar of Bois Marie 1962--64],
              A seminar directed by M. Demazure and A. Grothendieck with the
              collaboration of M. Artin, J.-E. Bertin, P. Gabriel, M.
              Raynaud and J-P. Serre,
              Revised and annotated edition of the 1970 French original},
 PUBLISHER = {Soci\'{e}t\'{e} Math\'{e}matique de France, Paris},
      YEAR = {2011},
     PAGES = {xxviii+610},
      ISBN = {978-2-85629-323-2},
   MRCLASS = {14L15},
  MRNUMBER = {2867621},
}

@article {MR218362,
    AUTHOR = {Cartier, P.},
     TITLE = {Modules associ\'es \`a{} un groupe formel commutatif.
              {C}ourbes typiques},
   JOURNAL = {C. R. Acad. Sci. Paris S\'er. A-B},
  FJOURNAL = {Comptes Rendus Hebdomadaires des S\'eances de l'Acad\'emie des
              Sciences. S\'eries A et B},
    VOLUME = {265},
      YEAR = {1967},
     PAGES = {A129--A132},
      ISSN = {0151-0509},
   MRCLASS = {14.50},
  MRNUMBER = {218362},
MRREVIEWER = {J.\ Dieudonn\'e},
}

@article {MR457458,
    AUTHOR = {Artin, M. and Mazur, B.},
     TITLE = {Formal groups arising from algebraic varieties},
   JOURNAL = {Ann. Sci. \'{E}cole Norm. Sup. (4)},
  FJOURNAL = {Annales Scientifiques de l'\'{E}cole Normale Sup\'{e}rieure. Quatri\`eme
              S\'{e}rie},
    VOLUME = {10},
      YEAR = {1977},
    NUMBER = {1},
     PAGES = {87--131},
      ISSN = {0012-9593},
   MRCLASS = {14L05 (14D15 14F20 14J25)},
  MRNUMBER = {457458},
MRREVIEWER = {Michiel Hazewinkel},
       URL = {http://www.numdam.org/item?id=ASENS_1977_4_10_1_87_0},
}

@book {Fontaine,
    AUTHOR = {Fontaine, J.-M.},
     TITLE = {Groupes {$p$}-divisibles sur les corps locaux},
      NOTE = {Ast\'{e}risque, No. 47-48},
 PUBLISHER = {Soci\'{e}t\'{e} Math\'{e}matique de France, Paris},
      YEAR = {1977},
     PAGES = {i+262},
   MRCLASS = {14L05},
  MRNUMBER = {0498610},
MRREVIEWER = {Loren D. Olson},
}

@article {Hoobler,
    AUTHOR = {Hoobler, R. T.},
     TITLE = {Cohomology of purely inseparable {G}alois coverings},
   JOURNAL = {J. Reine Angew. Math.},
  FJOURNAL = {Journal f\"{u}r die Reine und Angewandte Mathematik. [Crelle's
              Journal]},
    VOLUME = {266},
      YEAR = {1974},
     PAGES = {183--199},
      ISSN = {0075-4102},
   MRCLASS = {14G99 (12F15 14F99)},
  MRNUMBER = {364258},
MRREVIEWER = {G. A. Efroymson},
       DOI = {10.1515/crll.1974.266.183},
       URL = {https://doi-org.libproxy.berkeley.edu/10.1515/crll.1974.266.183},
}

@article {Ill79,
    AUTHOR = {Illusie, L.},
     TITLE = {Complexe de de\thinspace {R}ham-{W}itt et cohomologie
              cristalline},
   JOURNAL = {Ann. Sci. \'Ecole Norm. Sup. (4)},
  FJOURNAL = {Annales Scientifiques de l'\'Ecole Normale Sup\'erieure. Quatri\`eme
              S\'erie},
    VOLUME = {12},
      YEAR = {1979},
    NUMBER = {4},
     PAGES = {501--661},
      ISSN = {0012-9593},
   MRCLASS = {14F30},
  MRNUMBER = {565469},
MRREVIEWER = {William E. Lang},
       URL = {http://www.numdam.org/item?id=ASENS_1979_4_12_4_501_0},
}

@article {MR241435,
    AUTHOR = {Oda, T.},
     TITLE = {The first de {R}ham cohomology group and {D}ieudonn\'{e} modules},
   JOURNAL = {Ann. Sci. \'{E}cole Norm. Sup. (4)},
  FJOURNAL = {Annales Scientifiques de l'\'{E}cole Normale Sup\'{e}rieure. Quatri\`eme
              S\'{e}rie},
    VOLUME = {2},
      YEAR = {1969},
     PAGES = {63--135},
      ISSN = {0012-9593},
   MRCLASS = {14.55},
  MRNUMBER = {241435},
MRREVIEWER = {James Milne},
       URL = {http://www.numdam.org/item?id=ASENS_1969_4_2_1_63_0},
}

@article {Begueri,
    AUTHOR = {B\'{e}gueri, L.},
     TITLE = {Dualit\'{e} sur un corps local \`a corps r\'{e}siduel alg\'{e}briquement
              clos},
   JOURNAL = {M\'{e}m. Soc. Math. France (N.S.)},
  FJOURNAL = {M\'{e}moires de la Soci\'{e}t\'{e} Math\'{e}matique de France. Nouvelle S\'{e}rie},
    NUMBER = {4},
      YEAR = {1980/81},
     PAGES = {121},
      ISSN = {0037-9484},
   MRCLASS = {12B25 (12B20 14K15 14L20)},
  MRNUMBER = {615883},
MRREVIEWER = {Ernst-Wilhelm Zink},
}

@incollection {MR0244271,
    AUTHOR = {Grothendieck, A.},
     TITLE = {Le groupe de {B}rauer. {III}. {E}xemples et compl\'{e}ments},
 BOOKTITLE = {Dix expos\'{e}s sur la cohomologie des sch\'{e}mas},
    SERIES = {Adv. Stud. Pure Math.},
    VOLUME = {3},
     PAGES = {88--188},
 PUBLISHER = {North-Holland, Amsterdam},
      YEAR = {1968},
   MRCLASS = {14F22},
  MRNUMBER = {244271},
MRREVIEWER = {James\ Milne},
}

@incollection {MR1603480,
    AUTHOR = {Grothendieck, A.},
     TITLE = {Technique de descente et th\'{e}or\`emes d'existence en g\'{e}om\'{e}trie
              alg\'{e}brique. {II}. {L}e th\'{e}or\`eme d'existence en th\'{e}orie
              formelle des modules},
 BOOKTITLE = {S\'{e}minaire {B}ourbaki, {V}ol. 5},
     PAGES = {Exp. No. 195, 369--390},
 PUBLISHER = {Soc. Math. France, Paris},
      YEAR = {1995},
   MRCLASS = {14A15},
  MRNUMBER = {1603480},
}

@article {Milne76,
    AUTHOR = {Milne, J. S.},
     TITLE = {Duality in the flat cohomology of a surface},
   JOURNAL = {Ann. Sci. \'Ecole Norm. Sup. (4)},
  FJOURNAL = {Annales Scientifiques de l'\'Ecole Normale Sup\'erieure. Quatri\`eme
              S\'erie},
    VOLUME = {9},
      YEAR = {1976},
    NUMBER = {2},
     PAGES = {171--201},
      ISSN = {0012-9593},
   MRCLASS = {14F20 (14J20)},
  MRNUMBER = {0460331},
MRREVIEWER = {Lucile Begueri},
       URL = {http://www.numdam.org/item?id=ASENS_1976_4_9_2_171_0},
}

@article {MR0354694,
    AUTHOR = {Oort, F.},
     TITLE = {Dieudonn\'{e} modules of finite local group schemes},
   JOURNAL = {Nederl. Akad. Wetensch. Proc. Ser. A {\bf 77}=Indag. Math.},
    VOLUME = {36},
      YEAR = {1974},
     PAGES = {284--292},
   MRCLASS = {14L20},
  MRNUMBER = {0354694},
MRREVIEWER = {Michiel Hazewinkel},
}

@article {MR218361,
    AUTHOR = {Cartier, P.},
     TITLE = {Groupes formels associ\'{e}s aux anneaux de {W}itt g\'{e}n\'{e}ralis\'{e}s},
   JOURNAL = {C. R. Acad. Sci. Paris S\'{e}r. A-B},
  FJOURNAL = {Comptes Rendus Hebdomadaires des S\'{e}ances de l'Acad\'{e}mie des
              Sciences. S\'{e}ries A et B},
    VOLUME = {265},
      YEAR = {1967},
     PAGES = {A49--A52},
      ISSN = {0151-0509},
   MRCLASS = {14.50},
  MRNUMBER = {218361},
MRREVIEWER = {J. Dieudonn\'{e}},
}

@article {Bhatt,
    AUTHOR = {Bhatt, B.},
     TITLE = {Annihilating the cohomology of group schemes},
   JOURNAL = {Algebra Number Theory},
  FJOURNAL = {Algebra \& Number Theory},
    VOLUME = {6},
      YEAR = {2012},
    NUMBER = {7},
     PAGES = {1561--1577},
      ISSN = {1937-0652},
   MRCLASS = {14L15 (13H10 14F20 14K05)},
  MRNUMBER = {3007159},
MRREVIEWER = {Andy R. Magid},
       DOI = {10.2140/ant.2012.6.1561},
       URL = {https://doi-org.libproxy.berkeley.edu/10.2140/ant.2012.6.1561},
}

@article {MR800174,
    AUTHOR = {Ekedahl, T.},
     TITLE = {On the multiplicative properties of the de {R}ham-{W}itt
              complex. {II}},
   JOURNAL = {Ark. Mat.},
  FJOURNAL = {Arkiv f\"{o}r Matematik},
    VOLUME = {23},
      YEAR = {1985},
    NUMBER = {1},
     PAGES = {53--102},
      ISSN = {0004-2080},
   MRCLASS = {14F30 (18G15)},
  MRNUMBER = {800174},
MRREVIEWER = {F. Baldassarri},
       DOI = {10.1007/BF02384419},
       URL = {https://doi-org.libproxy.berkeley.edu/10.1007/BF02384419},
}

@incollection {MR563468,
    AUTHOR = {Raynaud, M.},
     TITLE = {``{$p$}-torsion'' du sch\'{e}ma de {P}icard},
 BOOKTITLE = {Journ\'{e}es de {G}\'{e}om\'{e}trie {A}lg\'{e}brique de {R}ennes ({R}ennes,
              1978), {V}ol. {II}},
    SERIES = {Ast\'{e}risque},
    VOLUME = {64},
     PAGES = {87--148},
 PUBLISHER = {Soc. Math. France, Paris},
      YEAR = {1979},
   MRCLASS = {14K30 (14L05)},
  MRNUMBER = {563468},
MRREVIEWER = {H. Gillet},
}

@incollection {MR563459,
    AUTHOR = {Breen, L.},
     TITLE = {Rapport sur la th\'{e}orie de {D}ieudonn\'{e}},
 BOOKTITLE = {Journ\'{e}es de {G}\'{e}om\'{e}trie {A}lg\'{e}brique de {R}ennes ({R}ennes,
              1978), {V}ol. {I}},
    SERIES = {Ast\'{e}risque},
    VOLUME = {63},
     PAGES = {39--66},
 PUBLISHER = {Soc. Math. France, Paris},
      YEAR = {1979},
   MRCLASS = {14L05},
  MRNUMBER = {563459},
MRREVIEWER = {Michiel Hazewinkel},
}

@article {ArtinMilne,
    AUTHOR = {Artin, M. and Milne, J. S.},
     TITLE = {Duality in the flat cohomology of curves},
   JOURNAL = {Invent. Math.},
  FJOURNAL = {Inventiones Mathematicae},
    VOLUME = {35},
      YEAR = {1976},
     PAGES = {111--129},
      ISSN = {0020-9910},
   MRCLASS = {14F20 (14F30 14H25)},
  MRNUMBER = {419450},
MRREVIEWER = {Gerhard Pfister},
       DOI = {10.1007/BF01390135},
       URL = {https://doi-org.libproxy.berkeley.edu/10.1007/BF01390135},
}

\end{document}